\documentclass[11pt]{article}
\usepackage[T1]{fontenc}
\usepackage{mathpazo}
\usepackage[margin=1in]{geometry}
\usepackage{amsmath,amssymb}
\usepackage{esint}     
\usepackage{amsthm}
\usepackage{mathrsfs}
\usepackage{enumerate}
\usepackage{booktabs}
\usepackage{xcolor}
\usepackage[colorlinks=true,linkcolor=blue!45!black,citecolor=blue!45!black,
            urlcolor=blue!45!black]{hyperref}

\numberwithin{equation}{section}

\newtheorem{theorem}{Theorem}[section]
\newtheorem{proposition}[theorem]{Proposition}
\newtheorem{lemma}[theorem]{Lemma}

\theoremstyle{definition}
\newtheorem{definition}[theorem]{Definition}
\newtheorem{assumption}[theorem]{Assumption}

\newtheorem{remark}[theorem]{Remark}
\newtheorem{example}[theorem]{Example}

\newcommand\R{{\mathbb{R}}}

\newcommand{\dd}{\mathrm{d}}
\newcommand\abs[1]{\lvert#1\rvert}

\newcommand\norm[1]{\lVert#1\rVert}

\DeclareMathOperator{\supp}{supp}
\DeclareMathOperator{\loc}{loc}

\title{\textbf{First-order commutator estimates for K\"all\'en--Lehmann type kernels}}
\author{David Lee\\[2pt]
\small School of Mathematical and Physical Sciences,
University of Technology Sydney (UTS)\\
\small \texttt{davidchanwoo.lee@uts.edu.au}
\and
Alex Rose\\[2pt]
\small Mathematical Sciences Institute,
Australian National University (ANU)\\
\small \texttt{alex.rose@anu.edu.au}}
\date{\today}

\begin{document}
\maketitle

\begin{abstract}
  Commutator estimates for the modulated energy are the main step in proving mean-field limits for Coulomb and Riesz
  gases. The sharp estimates of Rosenzweig and Serfaty [Comm.\ Pure Appl.\ Math.\ 79 (2026), 207--292] use the Caffarelli--Silvestre extension, which is specific to
  Riesz kernels. A natural question in relation to this is how much of the theory of Riesz gases extends to other interactions. In this article, we prove a first-order commutator estimate
  in dimension $d\ge3$ for K\"all\'en--Lehmann kernels $g=\int Y_m\,\varrho_0(\dd m)$, the positive superpositions of
  Yukawa potentials, under a condition comparing $g$ with its averages over small balls. This class contains the
  Riesz kernels with $d-2\le s<d$, the relativistic kernels, and some kernels which are not comparable to any Riesz kernel.
  The estimate has an error term that vanishes as the number $N$ of points tends to infinity, and for these Riesz
  kernels its rate matches that of Rosenzweig and Serfaty. Under a regularity assumption, this gives mean-field limits
  for the associated first-order flows.
\end{abstract}

\section{Introduction}\label{sec:intro}

Consider the pair-interaction Hamiltonian on $N$-tuples $X_N=(x_1,\dots,x_N)\in(\R^d)^N$,
\begin{equation}\label{eq:HN}
  H_N(X_N)=\frac12\sum_{1\le i\ne j\le N}g(x_i-x_j)+N\sum_{i=1}^N V(x_i),
\end{equation}
where $g$ is the \emph{pair-interaction potential} and $V$ the \emph{confining potential}, which keeps the points
from escaping to infinity. The factor $N$ in front of $V$ makes the two terms of the same order
$N^2$. With the empirical measure
$\mu_N:=\frac1N\sum_{i=1}^N\delta_{x_i}$ and the diagonal $\triangle=\{x=y\}$,
\begin{equation}\label{eq:HN-emp}
  H_N(X_N)=\frac{N^2}2\int_{\triangle^c}g(x-y)\,\dd\mu_N^{\otimes2}(x,y)+N^2\!\int_{\R^d}V\,\dd\mu_N .
\end{equation}
At inverse temperature $\beta=(k_BT)^{-1}>0$, the equilibrium statistical mechanics of the gas in contact with a
heat bath at temperature $T$ is governed by the Gibbs
measure
\begin{equation}\label{eq:gibbs}
  \dd\mathbb P_{N,\beta}(X_N):=\frac1{Z_{N,\beta}}\exp\{-\beta H_N(X_N)\}\,\dd X_N,
  \qquad
  Z_{N,\beta}:=\int_{(\R^d)^N}\exp\{-\beta H_N(X_N)\}\,\dd X_N,
\end{equation}
which is, at least formally, the invariant measure of the overdamped Langevin dynamics
\begin{equation*}
  \dd x_i=-\frac1N\nabla_{x_i}H_N(X_N)\,\dd t+\sqrt{\frac2{\beta N}}\,\dd W_i,\qquad i=1,\dots,N,
\end{equation*}
where the $W_i$ are independent Brownian motions in $\R^d$. Indeed, $p=e^{-\beta H_N}$ satisfies
$p\nabla H_N+\beta^{-1}\nabla p=0$, so it is a stationary solution of the Fokker--Planck equation
$\partial_tp=\frac1N\operatorname{div}(p\nabla H_N+\beta^{-1}\nabla p)$. The model case is the Coulomb or Riesz kernel
\begin{equation}\label{eq:riesz}
  g(x)=
  \begin{cases}
    \tfrac1s\,\abs x^{-s}, & s\ne0, \\[2pt]
    -\log\abs x,           & s=0,
  \end{cases}
  \qquad s\in[d-2,d),
\end{equation}
studied in detail by Serfaty and coauthors \cite{Ser15,Ser24} and surveyed in \cite{MR4431907}. We consider sequences $X_N$ whose
empirical measures $\mu_N$ converge weakly to a probability measure $\mu$ on $\R^d$. Under suitable hypotheses on $g$ and $V$,
$\frac1{N^2}H_N$ $\Gamma$-converges, with respect to this weak convergence, to the mean-field energy
\begin{equation}\label{eq:E}
  \mathcal H(\mu):=\frac12\iint_{\R^d\times\R^d}g(x-y)\,\dd\mu^{\otimes2}(x,y)+\int_{\R^d}V\,\dd\mu .
\end{equation}
Frostman's theorem \cite{Fro35} (see also \cite{Ser24}) says that $\mathcal H$ has a unique minimizer $\mu_V$, the
\emph{equilibrium measure}. It has compact support and is characterized by its Euler--Lagrange conditions: there is a
constant $c$ with
\begin{equation*}
  h^{\mu_V}+V\ge c\ \text{ quasi-everywhere on }\R^d,\qquad h^{\mu_V}+V=c\ \text{ quasi-everywhere on }\supp\mu_V,
\end{equation*}
where $h^{\mu_V}:=g*\mu_V$.
Thus the total potential felt by a test charge, $h^{\mu_V}+V$, is constant where the equilibrium charge sits and is no
smaller elsewhere. Here \emph{quasi-everywhere} means outside a set of zero capacity. A measure of finite energy, such as
$\mu_V$, does not charge such sets, so the equality also holds $\mu_V$-almost everywhere. Under the same
hypotheses $\frac1{N^2}H_N$ is equicoercive, so the empirical measures of minimizers of $H_N$ converge weakly to $\mu_V$,
and $\min H_N=N^2\mathcal H(\mu_V)+o(N^2)$ \cite{Ser24}. When $\mu_V$ is absolutely
continuous the Euler--Lagrange conditions yield the splitting formula
\cite[Ch.~5, Lemma~5.1]{Ser24}
\begin{equation}\label{eq:split}
  \frac1{N^2}H_N(X_N)=\mathcal H(\mu_V)+\frac1N\sum_{i=1}^N\big(h^{\mu_V}+V-c\big)(x_i)+F_{g}(X_N,\mu_V),
\end{equation}
whose quadratic remainder is the \emph{modulated energy}
\begin{equation}\label{eq:FN-intro}
  F_{g}(X_N,\mu):=\frac12\int_{\triangle^{c}}g(x-y)\,\dd(\mu_N-\mu)^{\otimes2}(x,y),\qquad \mu\in\mathcal P(\R^d).
\end{equation}
It is the interaction of the $N$ charges with a neutralizing background $-\mu$, without self-interactions, and it
measures how far $\mu_N$ is from $\mu$. To derive \eqref{eq:split}, insert $\mu_N=\mu_V+(\mu_N-\mu_V)$ into
\eqref{eq:HN-emp}. This gives
$\frac1{N^2}H_N(X_N)=\mathcal H(\mu_V)+\int(h^{\mu_V}+V)\,\dd(\mu_N-\mu_V)+F_g(X_N,\mu_V)$, where removing the diagonal
does not affect the terms containing $\mu_V$, since $\mu_V$ is absolutely continuous. As $\mu_N-\mu_V$ has
mass zero and $h^{\mu_V}+V=c$ $\mu_V$-almost everywhere, the middle term is $\int(h^{\mu_V}+V-c)\,\dd\mu_N$.

The modulated energy plays two roles. In equilibrium, the leading term $N^2\mathcal H(\mu_V)$ in \eqref{eq:split} depends only
on $\mu_V$, and configurations with the same limit can differ at the interparticle scale. The rest of \eqref{eq:split}
consists of the one-body term, which depends on the positions of individual points, and of $F_g(X_N,\mu_V)$, which
depends on their relative positions. So the modulated energy governs the next-order asymptotics of $H_N$ and of the
Gibbs measure \cite{SS15,RS16,PS17}. Along the dynamics, it serves as a Lyapunov-type
quantity: one shows that it stays small, and this proves the mean-field limit \cite{Due16,Ser20,NRS22}.

Let $v$ be a Lipschitz vector field. Move each point $x_i$ to $x_i+tv(x_i)$ and the background $\mu$ to its image
under $x\mapsto x+tv(x)$. The derivative of the modulated energy at $t=0$ is then $\frac12I_g(v,X_N,\mu)$, where
\begin{equation}\label{eq:Ig}
  I_{g}(v,X_N,\mu):=\int_{\triangle^{c}}\big(v(x)-v(y)\big)\cdot\nabla g(x-y)\,\dd(\mu_N-\mu)^{\otimes2}(x,y)
\end{equation}
is the \emph{first-order commutator}. If $v$ is constant then $I_g=0$, since translating the points and the
background together does not change $F_g$.

We now turn to the dynamics. The points $X_N^t=(x_1^t,\dots,x_N^t)$ evolve by a system of ODEs, $\mu_N^t$ is
their empirical measure, and the expected limit $\mu^t$ solves a mean-field PDE. For the flows of
Section~\ref{sec:mfl-limit} these are \eqref{eq:flow} and \eqref{eq:mfe}. Neither $\mu_N^t$ nor $\mu^t$ is a minimizer,
so \eqref{eq:split} is not available, but $F_g(X_N,\mu)$ makes sense for every $\mu$. Since $g$ is positive definite, Lemma~\ref{lem:coerc} and \eqref{eq:weak} show that it
controls a weak distance between $\mu_N$ and $\mu$ up to an error that vanishes as $N\to\infty$. We take $\mu=\mu^t$ and write
$F_N(t):=F_g(X_N^t,\mu^t)$.

In the dynamics, $v$ is the velocity of the limit. In the first-order flows of Section~\ref{sec:mfl-limit}, $M$ is a
constant $d\times d$ matrix whose symmetric part is positive semidefinite, and the limiting
density moves with velocity $v=-M\nabla(g*\mu^t)$, which is Lipschitz as long as $\mu^t$ stays regular
(Lemma~\ref{lem:vel}). Particle $i$ moves with velocity $-\frac1NM\sum_{j\ne i}\nabla g(x_i-x_j)$. Lipschitz continuity is what makes
the commutator tractable: the bound $\abs{v(x)-v(y)}\le\norm{\nabla v}\abs{x-y}$ cancels one power of $\abs{x-y}$ in the
singularity of $\nabla g$ in \eqref{eq:Ig}. This is why $\norm{\nabla v}$, rather than $\norm v_\infty$ alone, is the
natural size of $v$ in commutator estimates.

The commutator estimate turns this first variation into stability. Along the dynamics, $F_g$ changes at rate
$\frac12I_g$, up to a term of favorable sign (see \eqref{eq:dFN}). Suppose that $\abs{I_g}\le C(t)\big(F_g+\varepsilon_N\big)$
with $\varepsilon_N\to0$, and that $F_g\ge-C\varepsilon_N$. Then $D_N(t):=F_g+C\varepsilon_N\ge0$ satisfies
\begin{equation*}
  \frac{\dd}{\dd t}D_N(t)\le C(t)\,D_N(t)+C(t)\,\varepsilon_N,
\end{equation*}
and Gronwall's inequality gives
\begin{equation*}
  D_N(t)\le e^{\int_0^tC(s)\,\dd s}D_N(0)+\varepsilon_N\int_0^te^{\int_s^tC(r)\,\dd r}C(s)\,\dd s .
\end{equation*}
If $C$ is integrable on $[0,T]$, a small initial modulated energy therefore stays small up to time $T$. Since the modulated
energy controls the distance between $\mu_N^t$ and $\mu^t$, this gives the mean-field limit $\mu_N^t\rightharpoonup\mu^t$
(Theorem~\ref{thm:mfl}).

For the Coulomb and Riesz kernels with $s\in[d-2,d)$, the sharp commutator estimate is due to Rosenzweig and Serfaty
\cite{rosenzweig2025sharp} (see also \cite{Ros26}). Hess-Childs, Rosenzweig and Serfaty \cite{HRS25} extended it to
$0\le s<d$, including the sub-Coulomb range.

\begin{theorem}[Rosenzweig--Serfaty {\cite[Theorem~1.1]{rosenzweig2025sharp}}]\label{thm:RS}
  Let $g$ be the Riesz kernel \eqref{eq:riesz} with $s\in[d-2,d)$. There are constants $C_1,C_2$ depending only on $d$
  and $s$ with the following property: for every $N\ge1$, every configuration $X_N\in(\R^d)^N$ of distinct points, every probability density
  $\mu\in L^1\cap L^\infty(\R^d)$, which if $s\le0$ also satisfies $\iint\abs{g(x-y)}\,\dd\mu^{\otimes2}(x,y)<\infty$, and
  every Lipschitz vector field $v$, if $\lambda<1$ then
  \begin{equation}\label{eq:RS}
    \abs{I_g(v,X_N,\mu)}
    \le C_1\lVert\nabla v\rVert_{L^\infty}\left(F_g(X_N,\mu)+\frac{C_2}{N}\,\lambda^{-s}
    -\frac{\log\lambda}{2N}\,\mathbf 1_{\{s=0\}}\right),
    \qquad \lambda:=(N\lVert\mu\rVert_{L^\infty})^{-1/d}.
  \end{equation}
\end{theorem}

Since $s<d$, the error $\frac1N\lambda^{-s}=\lVert\mu\rVert_{L^\infty}^{s/d}N^{s/d-1}$ tends to $0$.

For $s\in(d-2,d)$ the Riesz kernel is, up to a constant, the fundamental solution of the nonlocal operator
$(-\Delta)^{(d-s)/2}$. Rosenzweig and Serfaty use the extension of Caffarelli and Silvestre \cite{MR2354493}, which
adjoins a variable $z$ and realizes $g$ as the restriction to $\R^d$ of the Green function of the local, degenerate
elliptic operator $-\nabla\cdot(\abs z^\gamma\nabla\,\cdot\,)$ on $\R^{d+1}$, with $\gamma=s-d+1\in(-1,1)$. There the
modulated energy becomes a weighted, renormalized Dirichlet energy of the potential of $\mu_N-\mu$, the commutator becomes
the integral of $\nabla v$ against the associated stress-energy tensor, and the point singularities are handled by
truncating the charges at small scales. The regularity theory for Muckenhoupt weights of Fabes, Kenig and Serapioni
\cite{MR643158} enters only at higher order. The two ingredients, a stress-energy identity for a local operator and a
truncation of the point charges, make sense for other kernels. The extension, however, realizes only fractional powers
of $-\Delta$, so the proof of Theorem~\ref{thm:RS} is restricted to the Riesz family. For a general kernel one
needs another local representation of the energy $\iint g(x-y)\,\dd\rho(x)\,\dd\rho(y)$ for which a stress-energy identity
holds.

Almost all of this theory is built on the Riesz structure of the kernel: its exact homogeneity, its Fourier
transform $\abs\xi^{s-d}$, and the extension. Homogeneity is used to blow up at the interparticle scale, and the
extension is used to localize the energy. Whether it holds for other interactions is the question of
\emph{universality}, raised by Serfaty \cite[Section~1.3]{Ser24}, see also \cite[Section~4.8]{SerICM18}. It is a natural open question and, as far as the authors are aware, it is largely unexplored.
With this in mind, we ask:
\begin{center}
  \emph{Which interaction kernels $g$ admit a commutator estimate of the form \eqref{eq:RS}, and hence a mean-field limit?}
\end{center}
Some answers are known. The works \cite{NRS22,HRS25} treat Riesz-type perturbations of the Riesz kernels, and the proof in
\cite{HRS25} averages over a family of Bessel-type kernels. For the Yukawa kernel $Y_m$, the fundamental solution of
$m^2-\Delta$, Jiang, Qiao, Wu and Zhang \cite{JQWZ26} recently proved a commutator estimate with constants uniform for
$0<m\le m_\ast$, together with the mean-field limit, for bounded densities and Lipschitz vector
fields. In this paper
we answer the question in $d\ge3$ for a class of kernels that arise as two-point functions in
Euclidean field theory.

\subsection{K\"all\'en--Lehmann kernels}
The kernels we study are among those that satisfy the Osterwalder--Schrader axioms of Euclidean field theory for a two-point function:
\begin{itemize}
  \item \emph{Euclidean invariance}: $g$ is invariant under translations and rotations, so $g(x)=g(\abs x)$,
  \item \emph{Reflection positivity}: $g$ is reflection positive in the sense of Definition~\ref{def:rp}, the Euclidean form
        of the positivity axiom obeyed by a Wightman field \cite{Wightman56,StreaterWightman,OS73,OS75},
  \item \emph{Temperedness}: $g\in\mathcal S'(\R^d)$, and $g$ is locally integrable on $\R^d\setminus\{0\}$.
  \item \emph{Clustering}: $g(x)\to0$ as $\abs x\to\infty$.
\end{itemize}

\begin{definition}[Reflection positivity]\label{def:rp}
  Let $\theta(x^0,\vec x)=(-x^0,\vec x)$ be the reflection in the hyperplane $\{x^0=0\}$, and
  $\R^d_+:=\{x\in\R^d:x^0>0\}$. A tempered distribution $g$ is \emph{reflection positive} if
  \begin{equation}\label{eq:rp}
    \big\langle g,\Phi_f\big\rangle\ge0\quad\text{for every } f\in C_c^\infty(\R^d_+),\qquad
    \Phi_f(z):=\int_{\R^d}\overline{f(\theta x)}\,f(x-z)\,\dd x,
  \end{equation}
  where $\langle\cdot,\cdot\rangle$ is the $\mathcal S'$--$\mathcal S$ duality. When $g$ is a function this reads
  $\iint\overline{f(\theta x)}\,g(x-y)\,f(y)\,\dd x\,\dd y\ge0$.
\end{definition}

A kernel satisfying these axioms has a \emph{K\"all\'en--Lehmann representation} \cite{Kallen52,Lehmann54}. See
\cite[Theorem~6.2.4]{GlimmJaffe} for the Lehmann spectral formula and \cite[(6.2.9)]{GlimmJaffe} for its Euclidean form.
On $\R^d\setminus\{0\}$ the kernel is a positive superposition $\int Y_m\,\varrho_0(\dd m)$ of Yukawa kernels, with a
polynomially bounded measure $\varrho_0$. Conversely, each $Y_m$ is reflection positive
\cite[Proposition~6.2.5]{GlimmJaffe}, and hence so is every such superposition. Without the clustering
condition one may have to add a nonnegative constant to the superposition, which corresponds to the vacuum
\cite[Theorem~1.9]{GubinelliCQFT}. This term is absent from the formula in \cite[Theorem~6.2.4]{GlimmJaffe}, whose
hypotheses do not contain clustering. For example, $g\equiv1$ satisfies the other three conditions, since
$\langle1,\Phi_f\rangle=\abs{\int f}^2$. It is not a superposition of Yukawa kernels, because such a superposition tends
to $0$ at infinity whenever it is finite at some point.
The test functions $\Phi_f$ vanish near the origin, so \eqref{eq:rp} does not see terms of $g$ supported at $\{0\}$. For
$d\ge3$, local integrability of $g$ at the origin is then equivalent to
$\int(1+m^2)^{-1}\varrho_0(\dd m)<\infty$. This is the condition in \cite[(6.2.9)]{GlimmJaffe}, where the measure is
written in the variable $m^2$. Without it the Euclidean form needs subtractions.
The basic example is the Coulomb kernel. It is the covariance of the Gaussian free field, and the
Hubbard--Stratonovich transformation rewrites the Coulomb gas in terms of that field \cite{Fro76,GlimmJaffe}.

The representation comes from the spectral theorem. By Osterwalder--Schrader reconstruction \cite{OS73,OS75},
reflection positivity gives a Hilbert space on which translations in $x^0$ act as $e^{-tH}$ with $H\ge0$, and Euclidean
invariance becomes Lorentz invariance. Decomposing the spectral measure of energy and momentum along the mass shells
$E^2=\abs p^2+m^2$ expresses the two-point function as a superposition of two-point functions of free fields of mass $m$,
whose Euclidean form is $Y_m$.

For a kernel $g$ we write $G(\eta):=\int_{\abs z<\eta}g(z)\,\dd z$ for $\eta>0$, and $\omega_d$ for the volume of the unit
ball.

\begin{definition}[Regular K\"all\'en--Lehmann kernels]\label{def:adm}
  Let $d\ge3$. A kernel $g:\R^d\setminus\{0\}\to(0,\infty)$ is a \emph{regular K\"all\'en--Lehmann kernel} if:
  \begin{itemize}
    \item \emph{K\"all\'en--Lehmann representation.} There is a positive Radon measure $\varrho_0$ on $[0,\infty)$ with
          $\int_{[0,\infty)}(1+m^2)^{-1}\varrho_0(\dd m)<\infty$ and
          \begin{equation}\label{eq:super}
            g(x)=\int_{[0,\infty)}Y_m(x)\,\varrho_0(\dd m),\qquad\text{equivalently}\qquad
            \widehat g(\xi)=\int_{[0,\infty)}\frac{\varrho_0(\dd m)}{\abs\xi^2+m^2}.
          \end{equation}
    \item \emph{Reverse density bound.} There is $c_\star>0$ with
          \begin{equation}\label{eq:A3}
            g(\eta)\ge c_\star\,\frac{G(\eta)}{\eta^d}\qquad\text{for }0<\eta\le1 .
          \end{equation}
  \end{itemize}
\end{definition}

Each $Y_m$ is radial and decreasing (Section~\ref{sec:prelim}), hence so is $g$, and $\omega_d\eta^dg(\eta)\le G(\eta)$. So \eqref{eq:A3} says that
$g(\eta)$ is comparable to its average over $B_\eta$ at small scales. The threshold $1$ is a normalization: if
\eqref{eq:A3} holds for $0<\eta\le\eta_0$, all results below hold with $\lambda\le1$ replaced by $\lambda\le\eta_0$ and the
same constants.

In the next example, $\varrho_0$ is computed from \eqref{eq:heatrep} for the Riesz kernels, and by Stieltjes
inversion of $\widehat g$ for the relativistic kernels and the kernel of $\log(1-\Delta)$, see
Appendices~\ref{app:rel} and~\ref{app:loglap}. For the
third kernel we start from $\varrho_0$ and compute $g$. The behaviour of $g$ near the origin,
and hence whether \eqref{eq:A3} holds, depends on $\varrho_0$ at large $m$.

\begin{example}\label{ex:kernels}
  Let $d\ge3$. The computations for the following kernels are in Appendix~\ref{app:examples}.
  \begin{enumerate}
    \item \emph{Coulomb and Riesz kernels.} For $s\in[d-2,d)$ the kernel $\frac1s\abs x^{-s}$ of \eqref{eq:riesz} is a
          regular K\"all\'en--Lehmann kernel. For $s>d-2$ its measure is $\varrho_0(\dd m)=c_{d,s}\,m^{s-d+1}\,\dd m$ with an
          explicit $c_{d,s}>0$, and for the Coulomb kernel $s=d-2$ it is $\varrho_0=d\,\omega_d\,\delta_0$. The reverse density
          bound \eqref{eq:A3} holds with equality, $c_\star=\frac{d-s}{d\,\omega_d}$ (Appendix~\ref{app:riesz}).
    \item \emph{Relativistic kernels.} For $\sigma\in(0,1)$ the Green function of $\frac1\sigma\big((1-\Delta)^\sigma-1\big)$,
          that is $\widehat g(\xi)=\sigma\big((1+\abs\xi^2)^\sigma-1\big)^{-1}$, is a regular K\"all\'en--Lehmann kernel. For
          $\sigma=\frac12$ the operator is $2(\sqrt{1-\Delta}-1)$, the relativistic kinetic energy with the rest mass
          removed. The measure $\varrho_0$ has an atom $\delta_0$, so $g$ contains $Y_0$ and decays like the Coulomb
          kernel, and a density of order $m^{1-2\sigma}$ at large $m$, so $g$ behaves like the Riesz kernel with
          $s=d-2\sigma$ at small scales. Condition \eqref{eq:A3} holds with $c_\star=c_\star(d,\sigma)$
          (Appendix~\ref{app:rel}).
    \item \label{ex:logcorr}\emph{A kernel not comparable to a Riesz kernel.} For $d=3$ and
          $\varrho_0(\dd m)=(1+\log m)\mathbf 1_{\{m\ge1\}}\,\dd m$,
          \begin{equation*}
            g(x)=\frac{e^{-\abs x}+E_1(\abs x)}{4\pi\abs x^2},\qquad E_1(r):=\int_r^\infty\frac{e^{-t}}t\,\dd t,
          \end{equation*}
          so $g(x)\sim\frac{\log(1/\abs x)}{4\pi\abs x^2}$ as $x\to0$. Condition \eqref{eq:A3} holds with $c_\star=\frac1{8\pi e}$, and
          $G(\eta)\le\eta(3+\log\frac1\eta)$ for $\eta\le1$. The computations are in Appendix~\ref{app:logcorr}.
    \item \emph{The kernel of $\log(1-\Delta)$.} The Green function of $\log(1-\Delta)$ has the K\"all\'en--Lehmann measure
          $\varrho_0(\dd m)=\delta_0+\frac{2m}{\log^2(m^2-1)+\pi^2}\mathbf 1_{\{m>1\}}\,\dd m$, but
          $\eta^dg(\eta)/G(\eta)\le C/\log(1/\eta)$, so it fails \eqref{eq:A3} and is not in the class
          (Appendix~\ref{app:loglap}).
    \item \emph{Sub-Coulomb and logarithmic kernels.} For $0<s<d-2$ the Riesz kernel is not of the form
          \eqref{eq:super}. The logarithmic kernels, among them the Coulomb kernel in dimension $2$, take negative
          values and are not superpositions of Yukawa kernels (Appendix~\ref{app:outside}).
  \end{enumerate}
\end{example}

\begin{remark}[On condition \eqref{eq:A3}]\label{rem:A3}
  Condition \eqref{eq:A3} is used twice. Here $\eta_i$ are the sweeping radii of Definition~\ref{def:trunc}, and
  the swept charge at $x_i$ is the balayage of $\delta_{x_i}$ onto $\partial B_{\eta_i}(x_i)$, see
  Definition~\ref{def:bal}. In Lemma~\ref{lem:coerc} it compares $g(\eta_i)$, which bounds the self-energy of the swept charge at $x_i$, with $g(4\eta_i)$, which is the interaction with its nearest neighbor or the cutoff value $g(\lambda)$, and for
  this a doubling bound $g(\eta)\le Cg(4\eta)$ would suffice. In the proof of Theorem~\ref{thm:kl_commutator} the error term of the single-mass estimate
  \eqref{eq:yk-bound} integrates to $\frac1{N^2}\sum_i\eta_i^{-d}G(\eta_i)$, and bounding this by
  $\frac1{N^2}\sum_ig(\eta_i)$ needs \eqref{eq:A3} itself. For the
  kernel of $\log(1-\Delta)$, $\eta^{-d}G(\eta)$ exceeds $g(\eta)$ by a factor at least of order $\log(1/\eta)$, so this
  step fails. We do not know whether \eqref{eq:A3} is necessary for an estimate of the form \eqref{eq:main}.
\end{remark}

\begin{remark}
  \label{rem:cbf}In the variable $u=\abs\xi^2$, the K\"all\'en--Lehmann representation \eqref{eq:super} reads
  \begin{equation*}
    \widehat g(\xi)=\frac{\varrho_0(\{0\})}{\abs\xi^2}+\int_{(0,\infty)}\frac{\tau(\dd t)}{\abs\xi^2+t},
  \end{equation*}
  where $\tau$ is the image of $\varrho_0$ restricted to $(0,\infty)$ under $m\mapsto m^2$, and
  $\int(1+t)^{-1}\tau(\dd t)<\infty$. So $u\mapsto\widehat g$ is a Stieltjes function with no constant term
  \cite[Definition~2.1]{SSV}, and by \cite[Theorem~7.3]{SSV} $\widehat g(\xi)=1/\Theta(\abs\xi^2)$ with $\Theta$ a
  complete Bernstein function. Thus $g$ is the Green function of $\Theta(-\Delta)$, the potential kernel of the Brownian
  motion subordinated by $\Theta$, killed at rate $\Theta(0)$ when $\Theta(0)>0$ \cite[Section~13.1]{SSV}.
\end{remark}

\subsection{Main results}
Our main result is a commutator estimate of the form \eqref{eq:RS} for every regular K\"all\'en--Lehmann kernel. We write
$\norm\mu$ and $\norm{\nabla\mu}$ for the $L^\infty$ norms of $\mu$ and $\nabla\mu$, $\norm v_\infty:=\sup\abs v$, and
$\norm{\nabla v}:=\operatorname{ess\,sup}\abs{\nabla v}$ with $\abs\cdot$ the operator norm.

\begin{theorem}\label{thm:main}
  Let $d\ge3$ and let $g$ be a regular K\"all\'en--Lehmann kernel. There are $C_1,C_2$ depending only on $d$ and
  $c_\star$ with the following property. Let $X_N$ be a configuration of distinct points, $\mu$ a bounded probability
  density with $\lambda=(N\norm\mu)^{-1/d}\le1$, and $v$ a bounded Lipschitz vector field. Then
  \begin{equation}\label{eq:main}
    \abs{I_g(v,X_N,\mu)}\le C_1\norm{\nabla v}\Big(F_g(X_N,\mu)+C_2\norm\mu\,G(2\lambda)\Big).
  \end{equation}
\end{theorem}

The error term tends to $0$ as $N\to\infty$, because $\lambda\to0$ and $G(\eta)\to0$ as $\eta\to0$. Consequently the
first-order flows driven by a regular K\"all\'en--Lehmann kernel have a mean-field limit, for initial
configurations with $F_N(0)\to0$, whenever the limiting density
stays regular (Theorem~\ref{thm:mfl}). We assume this regularity in Assumption~\ref{ass:mf}, together with
the absolute continuity of $t\mapsto F_N(t)$ and the differentiation in time of $g*\mu^t$ under the integral,
and do not prove these.

\begin{remark}[Comparison with Theorem~\ref{thm:RS}]\label{rem:RS}
  \begin{itemize}
    \item \emph{Kernels.} Theorem~\ref{thm:RS} covers the Riesz family with $s\in[d-2,d)$ in every dimension $d$,
          including the logarithmic case. Theorem~\ref{thm:main} requires $d\ge3$ but covers every regular
          K\"all\'en--Lehmann kernel. Its constant depends on $g$ only through $c_\star$ in \eqref{eq:A3}.
    \item \emph{Error term.} In \eqref{eq:main} the error is governed by $G(2\lambda)$, the mass of $g$ on a ball whose
          radius is twice the typical interparticle distance $\lambda$. For the Riesz kernels
          $\norm\mu G(2\lambda)=\frac{2^{d-s}d\,\omega_d}{s(d-s)}\cdot\frac{\lambda^{-s}}N$ (Appendix~\ref{app:riesz}), so
          Theorem~\ref{thm:main} recovers \eqref{eq:RS} for $d\ge3$.
    \item \emph{Hypotheses.} Theorem~\ref{thm:main} asks the same of $\mu$ as Theorem~\ref{thm:RS}. It asks in addition
          that $v$ be bounded, although $\norm v_\infty$ does not enter the estimate. This holds in the mean-field
          application, where $v=-M\nabla(g*\mu^t)$.
  \end{itemize}

  For a kernel outside the Riesz family, take the relativistic kernel of Example~\ref{ex:kernels} with $\sigma\in(0,1)$.
  Theorem~\ref{thm:RS} does not apply to it. Appendix~\ref{app:rel} gives $G(\eta)\le C_\sigma'\eta^{2\sigma}$ for $\eta$
  at most $1/(2m_\sigma)$, with $m_\sigma$ defined there, so for $N\norm\mu\ge(4m_\sigma)^d$ \eqref{eq:main} gives
  \begin{equation*}
    \abs{I_g(v,X_N,\mu)}\le C_1\norm{\nabla v}\Big(F_g(X_N,\mu)+C_2\,\frac{\lambda^{-(d-2\sigma)}}N\Big),
    \qquad C_1,C_2\text{ depending on }d,\sigma,
  \end{equation*}
  using $\norm\mu\lambda^{2\sigma}=\frac1N\lambda^{-(d-2\sigma)}$. This is the rate of \eqref{eq:RS} for the Riesz kernel
  with $s=d-2\sigma$, which has the same singularity at the origin, although $g$ decays like the Coulomb kernel at
  infinity.

  For the kernel in item~\ref{ex:logcorr} of Example~\ref{ex:kernels} and $N\norm\mu\ge8$, the bound on $G$
  gives $\norm\mu\,G(2\lambda)\le4\,\norm\mu^{2/3}N^{-1/3}\log(N\norm\mu)$. So for a fixed density the error in
  \eqref{eq:main} is of order $N^{-1/3}\log N$. Theorem~\ref{thm:RS} and the results of \cite{NRS22,HRS25} do not apply
  to this kernel, since it is not comparable to a Riesz kernel. The estimate for this kernel also does not
  follow by integrating the single-mass estimate of \cite{JQWZ26} over $m$, since that estimate is uniform only for $m\le m_\ast$ and the singularity of $g$
  at the origin comes from the large masses.
\end{remark}

The proof of Theorem~\ref{thm:main} follows \cite{rosenzweig2025sharp}, with the extension replaced by
the K\"all\'en--Lehmann representation. Since each $Y_m$ is the Green function of the local operator $L_m=m^2-\Delta$
on $\R^d$, a stress-energy identity holds for each mass, as in \cite{JQWZ26}. The proof has three parts.
\begin{enumerate}
  \item \emph{A single mass} (Section~\ref{sec:yukawa}). For $Y_m$ the commutator is written exactly as a stress integral,
        controlled by a field energy, plus three local errors, which gives Theorem~\ref{thm:yukawa_commutator}. The point charges are
        replaced by their \emph{balayage}, the sweeping of $\delta_{x_i}$ onto a small sphere around $x_i$, which leaves
        the field outside the sphere unchanged.
  \item \emph{Superposition} (Section~\ref{sec:superposition}). Integrating the single-mass estimate against $\varrho_0$
        gives the estimate for $g$ (Theorem~\ref{thm:kl_commutator}). The reverse density bound \eqref{eq:A3} controls
        the error terms.
  \item \emph{Coercivity and the mean-field limit} (Section~\ref{sec:mfl}). The modulated energy controls the close
        pairs, and a second application of \eqref{eq:A3} turns this into a bound on $\mathcal W$, which
        turns the estimate of part~2 into \eqref{eq:main}. A
        Gronwall argument then gives the mean-field limit under
        Assumption~\ref{ass:mf}.
\end{enumerate}
Two recent works are close to this strategy. The proof in \cite{HRS25} also writes the kernel as an average of simpler
kernels, but the family is adapted to the Riesz kernels. Here the average is the K\"all\'en--Lehmann representation,
which exists for every kernel in the class, and its building blocks $Y_m$ are Green functions of local operators, so
each satisfies a stress-energy identity. The work \cite{JQWZ26} proves a commutator estimate for a single Yukawa kernel
with constants uniform for $0<m\le m_\ast$. To integrate over the mass we need more, since $\varrho_0$ can have
unbounded support and infinite mass, as for the Riesz kernels. By the scaling $Y_m(x)=m^{d-2}Y_1(mx)$, mass $m$ with
interparticle distance $\lambda$ corresponds to mass $1$ with distance $m\lambda$, so large masses correspond to
$m\lambda\to\infty$, which bounded-mass estimates do not cover. So one needs constants uniform in all $m\ge0$,
including $m\to\infty$, and errors with explicit weights in $m$ that integrate to quantities expressed through $g$. Our
single-mass estimate provides this. It also regularizes the point charges differently, by balayage, and the mass of the
balayage carries the weight $(1+(m\eta)^2)^{-1}$.

Since $\eta^dY_m(\eta)\big/\int_{\abs z<\eta}Y_m(z)\,\dd z\to0$ as $m\eta\to\infty$, a single Yukawa kernel does
not satisfy \eqref{eq:A3} uniformly in $m$, and the error term of the single-mass estimate \eqref{eq:yk-bound} cannot be
absorbed into the self-energies
mass by mass. We therefore integrate the single-mass estimate over $m$ first and then use \eqref{eq:A3} for $g$.

\begin{remark}[Local methods]
  Our proof uses only local methods. Each $Y_m$ is the Green function of the local operator $m^2-\Delta$ on
  $\R^d$, so no extension is needed. Kwa\'snicki and Mucha \cite{MR3859452} construct an extension problem for the operators $\Theta(-\Delta)$ with $\Theta$
  a complete Bernstein function. By Remark~\ref{rem:cbf}, every K\"all\'en--Lehmann kernel is the Green function of such
  an operator, so one could instead try to run the argument of \cite{rosenzweig2025sharp} on this extension in
  place of the Caffarelli--Silvestre extension. For a general $\Theta$
  this extension comes from Krein's spectral theory of strings, and its coefficient is not explicit. Only a few explicit
  cases are known \cite[Section~5]{MR3859452}. For the relativistic kernel of Example~\ref{ex:kernels} with $\sigma=\frac12$
  the coefficient is a multiple of $e^{-2t}$, which is not homogeneous. The truncation
  estimates of \cite{rosenzweig2025sharp} use the explicit power weight of the Caffarelli--Silvestre extension and the
  homogeneity of the extended Green function, and we did not find a replacement for them under a condition such as \eqref{eq:A3}.
\end{remark}

\section{Preliminaries and notation}\label{sec:prelim}
From now on $d\ge3$ and $m\ge0$. Let $L_m:=m^2-\Delta$ and let $Y_m$ be its fundamental solution,
\begin{equation*}
  L_mY_m=\delta_0\ \text{ in }\mathcal D'(\R^d),\qquad \widehat{Y_m}(\xi)=\frac1{\abs\xi^2+m^2},
\end{equation*}
with the Fourier transform $\widehat f(\xi)=\int_{\R^d}f(x)e^{-ix\cdot\xi}\,\dd x$. Let
$p_t(x)=(4\pi t)^{-d/2}e^{-\abs x^2/(4t)}$ be the heat kernel. Both sides of
\begin{equation}\label{eq:heatrep}
  Y_m(x)=\int_0^\infty e^{-m^2t}\,p_t(x)\,\dd t
\end{equation}
have Fourier transform $\int_0^\infty e^{-t(\abs\xi^2+m^2)}\,\dd t=(\abs\xi^2+m^2)^{-1}$. Each $p_t$ is radial, positive and
strictly decreasing in $\abs x$, hence so is $Y_m$, and we write $Y_m'$ for the derivative of its radial profile. Since
$\int p_t=1$, Tonelli gives $\int_{\R^d}Y_m=\int_0^\infty e^{-m^2t}\,\dd t=m^{-2}$ for $m>0$. For $m=0$ the substitution
$\tau=\abs x^2/(4t)$ gives $Y_0(x)=c_d\abs x^{2-d}$ with $c_d=\Gamma(d/2-1)/(4\pi^{d/2})$, the Coulomb kernel. Since
$\abs{\partial^\alpha p_t(x)}\le C_\alpha t^{-(d+\abs\alpha)/2}e^{-\abs x^2/(8t)}$ and $e^{-m^2t}\le1$, the substitution
$t=\abs x^2\tau$ in \eqref{eq:heatrep} gives
\begin{equation}\label{eq:kernelbd}
  \abs{\partial^\alpha Y_m(x)}\le C_\alpha\,\abs x^{2-d-\abs\alpha}\int_0^\infty \tau^{-\frac{d+\abs\alpha}2}e^{-\frac1{8\tau}}\,\dd\tau
  =C\,\abs x^{2-d-\abs\alpha},
\end{equation}
with $C=C(d,\alpha)$ independent of $m$. Since
$m^2t+\frac{\abs x^2}{8t}\ge\frac{m\abs x}{\sqrt2}$, the integrand is at most
\begin{equation*}
  e^{-m\abs x/\sqrt2}(4\pi t)^{-d/2}e^{-\abs x^2/(8t)},
\end{equation*}
and the integral of the last factor is $Y_0(x/\sqrt2)$, so
\begin{equation}\label{eq:tail}
  Y_m(x)\le2^{\frac{d-2}2}\,Y_0(x)\,e^{-m\abs x/\sqrt2}.
\end{equation}
If $m\abs x\le1$, then $m^2t\le1$ for $t\le\abs x^2$, and the substitution $\tau=\abs x^2/(4t)$ gives
\begin{equation}\label{eq:Ylower}
  Y_m(x)\ge e^{-1}\int_0^{\abs x^2}p_t(x)\,\dd t=\frac{\abs x^{2-d}}{4e\,\pi^{d/2}}\int_{1/4}^\infty \tau^{\frac d2-2}e^{-\tau}\,\dd\tau
  =:c_1\abs x^{2-d}\qquad(m\abs x\le1).
\end{equation}
Define the ball integral and the screening weight
\begin{equation}\label{eq:Vkappa}
  \mathcal V_m(\eta):=\int_{B_\eta}Y_m,\qquad\kappa_m(\eta):=\frac1{1+(m\eta)^2}.
\end{equation}
By \eqref{eq:kernelbd} and $\int Y_m=m^{-2}$,
\begin{equation}\label{eq:Yupper}
  \mathcal V_m(\eta)\le\min\{C_0\eta^2,\,m^{-2}\},\qquad C_0=C_0(d).
\end{equation}
Conversely, let $r:=\min\{\eta,1/m\}$. By \eqref{eq:Ylower}, $\mathcal V_m(\eta)\ge\int_{B_r}c_1\abs z^{2-d}\,\dd z
  =\frac{c_1d\,\omega_d}2\,r^2$, while $\eta^2\kappa_m(\eta)=\eta^2/(1+m^2\eta^2)\le\min\{\eta^2,m^{-2}\}=r^2$. Hence
\begin{equation}\label{eq:kappaV}
  \eta^2\kappa_m(\eta)\le C\,\mathcal V_m(\eta),\qquad C=C(d).
\end{equation}

For $v$ we use $\abs{v(x)-v(y)}\le\norm{\nabla v}\,\abs{x-y}$ and $\abs{\operatorname{div}v}\le d\,\norm{\nabla v}$.
We write $\dd S$ for surface measure on a sphere and $n$ for the outward unit normal of the ball it bounds. Repeated
coordinate indices $j,k,l$ are summed from $1$ to $d$ (summation convention). In the statements of results we write these
sums out.

For distinct $x_1,\dots,x_N$ we set $\nu:=\mu_N-\mu$. For a finite signed measure $\rho$ the \emph{Yukawa commutator} and
the \emph{Yukawa energy} are
\begin{equation}\label{eq:Im}
  I_m(\rho):=\int_{\triangle^c}\big(v(x)-v(y)\big)\cdot\nabla Y_m(x-y)\,\dd\rho^{\otimes2}(x,y),
  \qquad
  \mathcal E_m[\rho]:=\iint_{\R^d\times\R^d}Y_m(x-y)\,\dd\rho(x)\,\dd\rho(y),
\end{equation}
whenever the integrals converge absolutely. Thus $I_m(\nu)=I_{Y_m}(v,X_N,\mu)$. We say that $\rho$ has \emph{finite energy}
if $\iint Y_m(x-y)\,\dd\abs\rho(x)\,\dd\abs\rho(y)<\infty$.

\section{The Yukawa kernel, its balayage and the Yukawa commutator estimate}\label{sec:yukawa}

This section proves Theorem~\ref{thm:yukawa_commutator}. We first regularize the potential of a point charge
without changing it outside a small ball $B_\eta$. Inside the ball we replace $Y_m$ by the $L_m$-harmonic function with
the same values on $\partial B_\eta$. This removes the singularity and keeps the exterior field exactly. The charge of the
new potential has mass at most $C_d(1+(m\eta)^2)^{-1}$, see \eqref{eq:mass} below, and this screening is what allows the integration over $m$ in
Section~\ref{sec:superposition}. Balayage is classical \cite{MR1814344}. For $L_m$ we build it
from the Dirichlet problem, for fixed $\eta>0$,
\begin{equation}\label{eqn:Dirichlet_problem}
  L_mh_m=0\ \text{ in }B_\eta,\qquad h_m=Y_m(\eta)\ \text{ on }\partial B_\eta .
\end{equation}

\begin{lemma}\label{lem:dirichlet}
  Problem \eqref{eqn:Dirichlet_problem} has a unique solution $h_m\in C^\infty(\overline{B_\eta})$. It is radial, and we write
  $h_m(r)$ for its profile. It satisfies $0<h_m\le Y_m(\eta)$ and $h_m'(\eta)\ge0$, with $h_m'(\eta)>0$ if $m>0$ and
  $h_0\equiv Y_0(\eta)$.
\end{lemma}

\begin{proof}
  By \cite[Theorem~8.3]{MR1814364} the problem has a unique weak solution, by
  \cite[Theorem~8.14]{MR1814364} it lies in $C^\infty(\overline{B_\eta})$, and it is radial
  by uniqueness and rotation invariance. If $m=0$ the constant $Y_0(\eta)$ solves it, so
  $h_0\equiv Y_0(\eta)$.

  The weak maximum principle \cite[Corollary~3.2]{MR1814364} for
  $\Delta-m^2$, applied to $h_m$ and to $-h_m$, gives $0\le h_m\le Y_m(\eta)$. The strong maximum principle
  \cite[Theorem~3.5]{MR1814364} excludes an interior minimum $0$, so $h_m>0$.

  Since $h_m\le h_m(\eta)$ in $B_\eta$,
  $h_m'(\eta)\ge0$. If $m>0$, a constant $c$ solves $L_mc=0$ only if $c=0\ne Y_m(\eta)$, so $h_m$ is not constant. Then
  $h_m<Y_m(\eta)$ in $B_\eta$ by \cite[Theorem~3.5]{MR1814364}, and Hopf's lemma \cite[Lemma~3.4]{MR1814364} gives
  $h_m'(\eta)>0$.
\end{proof}

\begin{definition}\label{def:bal}
  The \emph{swept potential} for $Y_m$ is
  \begin{equation*}
    \widetilde{Y}_m=
    \begin{cases}
      h_m & \text{in } B_\eta,                 \\[2pt]
      Y_m & \text{in } \R^{d}\setminus B_\eta,
    \end{cases}
  \end{equation*}
  the \emph{balayage} of $\delta_0$ onto $\partial B_\eta$ is $\beta_m:=L_m\widetilde{Y}_m$, and the \emph{deficit} is
  $w_m:=Y_m-Y_m*\beta_m$.
\end{definition}

By Proposition~\ref{prop:bal} below, $\beta_m$ is the charge whose potential is $\widetilde Y_m$. Since
$\widetilde Y_m$ is $L_m$-harmonic on both sides of $\partial B_\eta$, this charge lives on the sphere, where the normal
derivative of $\widetilde Y_m$ jumps. The deficit $w_m$ is the change in potential caused by the sweeping.

\begin{proposition}\label{prop:bal}
  Let $\beta_m$ and $w_m$ be the balayage and deficit of Definition~\ref{def:bal}.
  \begin{enumerate}
    \item $\beta_m$ is a nonnegative measure, uniform on $\partial B_\eta$, given by $\beta_m=(h_m'(\eta)-Y_m'(\eta))\,\dd S$.
    \item $Y_m*\beta_m=\widetilde{Y}_m$, in particular
          \begin{equation}\label{eq:ext}
            Y_m*\beta_m=Y_m\ \text{ on }\R^{d}\setminus B_\eta,\qquad L_m(Y_m*\beta_m)=0\ \text{ in }B_\eta,\qquad Y_m*\beta_m\le Y_m .
          \end{equation}
    \item $w_m\ge0$ is supported in $\overline{B_\eta}$, vanishes on $\partial B_\eta$, and solves $L_m w_m=\delta_0$ in
          $\mathcal D'(B_\eta)$.
    \item For every $\psi\in C^{2}(\overline{B_\eta})$,
          \begin{equation}\label{eq:mv}
            \langle\beta_m,\psi\rangle=\psi(0)-\int_{B_\eta}w_m\,L_m\psi .
          \end{equation}
    \item With $\psi\equiv1$ in \eqref{eq:mv}, the mass of $\beta_m$ is positive and screened,
          \begin{equation}\label{eq:mass}
            0<\beta_m(\partial B_\eta)=1-m^{2}\!\int_{B_\eta}w_m\le C_d\,\kappa_m(\eta)\qquad \text{for $m\ge0$ and $\eta>0$},
          \end{equation}
          with $\kappa_m$ from \eqref{eq:Vkappa} and $C_d:=2d$.
  \end{enumerate}
\end{proposition}

The proof is in Section~\ref{subsec:prop_balayage}. If $L_m\psi=0$ in $B_\eta$, then \eqref{eq:mv} reads
$\langle\beta_m,\psi\rangle=\psi(0)$, a mean-value formula with respect to $\beta_m$. For $m=0$ the measure $\beta_0$ is
the normalized surface measure on $\partial B_\eta$, and this is the mean-value property of harmonic functions. For
$m>0$ the mass $1-m^2\int_{B_\eta}w_m$ of $\beta_m$ is less than one, which reflects the screening.

The stress-energy tensor approach to modulated-energy estimates was developed by Serfaty \cite{Ser20} for Coulomb
and Riesz interactions and used by Rosenzweig and Serfaty \cite{rosenzweig2025sharp} for their sharp estimate.
As in \cite{JQWZ26}, we use the stress-energy tensor of $L_m$. Compared with the Coulomb case, the zeroth-order
term of $L_m$ adds the isotropic part $-\frac12m^2u^2\delta_{kj}$.

\begin{definition}[Yukawa stress tensor]\label{def:stress}
  For a field $u$ set
  \begin{equation}\label{eq:T}
    T_{kj}[u]:=\partial_k u\,\partial_j u-\tfrac12\delta_{kj}\big(\abs{\nabla u}^{2}+m^{2}u^{2}\big).
  \end{equation}
  For a vector field $v$ we write $\nabla v:T[u]:=\sum_{j,k=1}^d\partial_jv_k\,T_{kj}[u]$.
\end{definition}

\begin{remark}[Meaning of the stress tensor]\label{rem:stress}
  $T[u]$ is a screened version of the Maxwell stress tensor of electrostatics. If $u=Y_m*\rho$ is the potential of a charge
  $\rho$, then \eqref{eq:divT} below gives
  \begin{equation*}
    \operatorname{div}T[u]=-(L_mu)\,\nabla u=-\rho\,\nabla u .
  \end{equation*}
  The right side is the force density that the field exerts on the charge, and it vanishes where there is no charge. So
  the total force $-\int_\Omega\rho\,\nabla u$ on the charge in a region $\Omega$ equals the flux
  $\int_{\partial\Omega}T[u]\,n\,\dd S$ of the stress through its boundary. This is what makes the stress tensor useful here: the force on a point charge, which is
  singular, can be read off on a small sphere around it, where the field is regular.

  The identity is an instance of Noether's theorem: translation invariance of the field energy
  $E[u]=\frac12\int(\abs{\nabla u}^2+m^2u^2)\,\dd x$ yields a local balance law. To see this, deform $u$ by a
  vector field, $u_t(x)=u(x+t\,v(x))$. A change of variables gives $\frac{\dd}{\dd t}\big|_{t=0}E[u_t]=\int\nabla v:T[u]$,
  while differentiating under the integral and integrating by parts gives $\int(L_mu)\,v\cdot\nabla u$. Integrating the
  first expression by parts and comparing the two for every $v$ gives $\operatorname{div}T[u]=-(L_mu)\nabla u$. For a smooth charge,
  Step~1 of the proof of Theorem~\ref{thm:yukawa_commutator} shows that
  \begin{equation*}
    I_m(\rho)=2\int\rho\,v\cdot\nabla u\,\dd x=2\int\nabla v:T[u]\,\dd x .
  \end{equation*}
  Thus the commutator is twice the first variation of the field energy under transport by $v$. Since $T[u]$ is quadratic
  in $\nabla u$ and $u$, the variation is bounded by $\norm{\nabla v}$ times the field energy.
\end{remark}

\begin{definition}[Swept fluctuation]\label{def:trunc}
  Fix $m\ge0$, distinct points $x_1,\dots,x_N\in\R^d$, and a bounded probability density $\mu$ on $\R^d$. Put
  $r_i=\min_{j\ne i}\abs{x_i-x_j}$, the distance from $x_i$ to its nearest neighbor, with $r_1=+\infty$ if $N=1$,
  $\lambda=(N\norm{\mu})^{-1/d}$, and the \emph{sweeping radii} $\eta_i=\tfrac14\min(r_i,\lambda)$, so that the balls
  $\overline{B_{\eta_i}(x_i)}$ are disjoint. Let $\beta_i:=\beta_m(\cdot-x_i)$ be the balayage of
  Definition~\ref{def:bal} with $\eta=\eta_i$, translated to $x_i$. It depends on $m$, as do the objects introduced in the proof of
  Theorem~\ref{thm:yukawa_commutator}, but we do not show this dependence in their notation. The \emph{swept fluctuation} is
  $\bar\nu=\tfrac1N\sum_i\beta_i-\mu$ and its potential $\bar u=Y_m*\bar\nu$. We also set $\mathcal W_m:=\mathcal{E}_m[\bar\nu]+\tfrac1{N^{2}}\sum_i Y_m(\eta_i)$. Step~2 of the
  proof of Theorem~\ref{thm:yukawa_commutator} shows that $\mathcal E_m[\bar\nu]$ is finite.
\end{definition}

The scale $\lambda$ is chosen so that a ball of radius $\lambda$ carries background mass at most
$\omega_d\lambda^d\norm\mu=\omega_d/N$, comparable to the mass of one particle. The radii $\eta_i$ adapt to the
configuration and are at most $\lambda/4$. The factor $\frac14$ makes even the doubled balls $B_{2\eta_i}(x_i)$ disjoint,
see \eqref{eq:geom} below, which leaves room for local elliptic estimates around each swept charge. Small radii cost
self-energy, and Lemma~\ref{lem:coerc} shows that this cost is paid by the interaction of close pairs.

The next theorem bounds the commutator of the singular fluctuation $\nu$ by these regularized quantities, with a
constant independent of $m$ and an error term whose dependence on $m$ is explicit. The return to the modulated energy
$F_g$ comes after integration over $m$, in Section~\ref{sec:mfl}.

\begin{theorem}[Commutator estimate for the Yukawa kernel]\label{thm:yukawa_commutator}
  In the setting of Definition~\ref{def:trunc}, let $v$ be a bounded Lipschitz vector field. There is $C=C(d)$,
  independent of $m$, such that
  \begin{equation}\label{eq:yk-bound}
    \abs{I_m(\nu)}\le C\norm{\nabla v}\Big(\mathcal W_m+\frac1{N^2}\sum_i\frac{\mathcal V_m(\eta_i)}{\eta_i^d}\Big).
  \end{equation}
\end{theorem}

The first term in the bracket of \eqref{eq:yk-bound} is the field energy of the swept fluctuation together with
$\frac1{N^2}\sum_iY_m(\eta_i)$, which bounds the self-energies of the
swept charges by \eqref{eq:selfenergy}. The second term, the
error term, is $\frac{\omega_d}{N^2}$ times the sum of the averages of $Y_m$ over the balls $B_{\eta_i}$. It accounts
for the background $\mu$ near the sweeping balls, where the swept charges differ from
the point charges, and for the force on the swept charges. Each of them feels the field of the other charges on its sphere
rather than at its center while $v$ varies across the sphere. The error term is not bounded by the self-energies
uniformly in $m$, since $\eta^dY_m(\eta)/\mathcal V_m(\eta)\to0$ as $m\eta\to\infty$. This is why the theorem
keeps the error term separate, with its dependence on $m$, instead of absorbing it into $\mathcal W_m$ at each
mass. After integration over $m$,
\eqref{eq:A3} bounds it by the self-energies, see Section~\ref{sec:superposition}.
\subsection{Proof of Theorem~\ref{thm:yukawa_commutator}}

The proof writes $I_m(\nu)$ exactly as a stress integral of the swept fluctuation plus three local corrections, and bounds
each piece. The stress integral need not be positive, but it is bounded by the field energy, which is.

Throughout the proof we write $B_i:=B_{\eta_i}(x_i)$ and let $h_i$ be the radial profile of the solution of
\eqref{eqn:Dirichlet_problem} with $\eta=\eta_i$, so that this solution on $B_i$ is $h_i(\abs{\cdot-x_i})$. We put
$b_i:=h_i'(\eta_i)-Y_m'(\eta_i)$, and let $U:=Y_m*\mu$ and $u:=Y_m*\nu$ be the potentials of the background and of
the fluctuation, $\widetilde u_i:=\frac1NY_m*\beta_i$ that of the $i$th swept charge, $w_i:=Y_m(\cdot-x_i)-Y_m*\beta_i$
the deficit of its sweeping, and
\begin{equation}\label{eq:Ri}
  R_i:=\frac1N\sum_{j\ne i}Y_m(\cdot-x_j)-U
\end{equation}
the potential of all charges except the $i$th, and $P_i:=Y_m*(\mu\mathbf 1_{B_{2\eta_i}(x_i)})$ the potential of the
background near $x_i$. The force, background and self-field terms $\mathcal F$, $\mathcal B$ and $\mathcal S$ are
\begin{align}
  \mathcal F & :=-\frac2N\sum_i\int_{\partial B_i}\big(v-v(x_i)\big)\cdot\nabla R_i\,\dd\beta_i,\notag     \\
  \mathcal B & :=-\frac2N\sum_i\int_{B_i}\big((v-v(x_i))\cdot\nabla w_i\big)\,\mu\,\dd x,\label{eq:pieces} \\
  \mathcal S & :=-2\sum_i\int_{\R^d}\nabla v:T[\widetilde u_i]\,\dd x.\notag
\end{align}
The proof rests on the identity
\begin{equation}\label{eq:yk-decomp}
  I_m(\nu)=2\int_{\R^d}\nabla v:T[\bar u]\,\dd x+\mathcal F+\mathcal B+\mathcal S .
\end{equation}
The stress integral is the response of the field of the whole swept fluctuation to the deformation generated by $v$
(Remark~\ref{rem:stress}). The term $\mathcal F$ measures the variation of $v$ across the sweeping spheres, $\mathcal B$ the
interaction of the removed potentials $w_i$ with $\mu$, and $\mathcal S$ removes the self-fields of the swept charges,
which the stress integral contains but the commutator, which excludes the diagonal, does not.

Steps~1 to~3 prove \eqref{eq:yk-decomp} and Steps~4 to~6 bound its terms.
\begin{enumerate}[\itshape Step 1.]
  \item For a smooth charge $\rho$ and $u=Y_m*\rho$, the identity $\partial_jT_{kj}[u]=-\partial_ku\,L_mu$ and an
        integration by parts give $I_m(\rho)=2\int\nabla v:T[u]$, and $\abs{I_m(\rho)}$ is at most
        $(d+2)\norm{\nabla v}\,\mathcal E_m[\rho]$. A point charge has infinite energy, so Steps~2 and~3 replace $\nu$ by a
        charge of finite energy.
  \item Expanding $\nu^{\otimes2}$ off the diagonal gives
        \begin{equation*}
          I_m(\nu)=\frac2N\sum_iv(x_i)\cdot\nabla R_i(x_i)-2\int v\cdot\nabla u\,\mu\,\dd x ,
        \end{equation*}
        in which particle $i$ feels only the other particles and the background. Sweeping each $\delta_{x_i}$ onto $\partial B_i$
        gives a charge of finite energy whose potential $\bar u$ equals $R_i+\widetilde u_i$ near $x_i$. This
        determines the jump of $\nabla \bar u$ across $\partial B_i$.
  \item Applying Step~1 to $\bar u$, the jumps across the spheres produce the integrals
        $\int_{\partial B_i}v\cdot\nabla R_i\,\dd\beta_i$. The mean-value identity \eqref{eq:mv}, applied to $R_i+P_i$, turns
        $\int_{\partial B_i}\nabla R_i\,\dd\beta_i$ into $\nabla R_i(x_i)$ plus an integral of $\mu\nabla w_i$, so
        the point values $v(x_i)\cdot\nabla R_i(x_i)$ cancel against Step~2, leaving the identity \eqref{eq:yk-decomp}.
  \item The stress integral is bounded by Step~1. The self-field correction $\mathcal S$ is bounded by
        $(d+2)\norm{\nabla v}$ times the sum of the energies of the individual swept charges, each at most
        $Y_m(\eta_i)/N^2$, and $\mathcal B$ is controlled by $\int_{B_i}\abs{x-x_i}\abs{\nabla w_i}\le C\mathcal V_m(\eta_i)$.
  \item On $\partial B_i$, $\abs{v-v(x_i)}\le\norm{\nabla v}\,\eta_i$ and $\beta_i$ has mass at most
        $C_d\kappa_m(\eta_i)$, so particle $i$ contributes at most $\frac{2C_d}N\norm{\nabla v}\,\eta_i\,\kappa_m(\eta_i)\,Q_i$
        to $\mathcal F$, with $Q_i=\max_{\partial B_i}\abs{\nabla R_i}$. A subharmonicity estimate and the disjointness of the balls
        $B_{2\eta_i}(x_i)$ give
        \begin{equation*}
          Q_i\le\Big(\frac1{\omega_d\eta_i^d}\int_{B_{2\eta_i}(x_i)}\abs{\nabla R_i}^2\Big)^{1/2}+C\norm\mu\,\eta_i,
          \qquad\sum_i\int_{B_{2\eta_i}(x_i)}\abs{\nabla R_i}^2\le2\,\mathcal W_m .
        \end{equation*}
  \item Summing over $i$, Young's inequality and
        \eqref{eq:kappaV} bound $\mathcal F$ by $\mathcal W_m$ plus the error term of \eqref{eq:yk-bound}. Since
        $\eta_i\le\lambda/4$, we have $\norm\mu=(N\lambda^d)^{-1}\le(N\eta_i^d)^{-1}$, so the terms with
        $\norm\mu$ are also bounded by the error term.
\end{enumerate}

\begin{proof}[Proof of Theorem~\ref{thm:yukawa_commutator}]
  By Proposition~\ref{prop:bal}, applied at $x_i$ with $\eta=\eta_i$, we have $\beta_i=b_i\,\dd S$ on $\partial B_i$ with
  \begin{equation}\label{eq:massi}
    b_i\,\abs{\partial B_i}=\beta_i(\partial B_i)\le\min\{1,\,C_d\,\kappa_m(\eta_i)\},
  \end{equation}
  $Y_m*\beta_i$ equals $Y_m(\cdot-x_i)$ outside $B_i$ and $h_i(\abs{\cdot-x_i})\le Y_m(\eta_i)$ inside, and
  $0\le w_i\le Y_m(\cdot-x_i)$ with $w_i=0$ outside $B_i$. For $j\ne i$ both $\eta_i$ and $\eta_j$ are at most
  $\frac14\abs{x_i-x_j}$, so
  \begin{equation}\label{eq:geom}
    2\eta_i+2\eta_j\le\abs{x_i-x_j}.
  \end{equation}
  Hence the doubled balls $B_{2\eta_i}(x_i)$ are disjoint, and each lies in $B_{r_i}(x_i)$, which contains no other particle.

  \emph{Step 1.} In this step $u$ denotes a general field. For $u\in C^2$, differentiating \eqref{eq:T} gives
  \begin{equation*}
    \partial_jT_{kj}[u]=\partial_j\partial_ku\,\partial_ju+\partial_ku\,\Delta u-\partial_lu\,\partial_k\partial_lu-m^2u\,\partial_ku .
  \end{equation*}
  The first and third terms cancel after renaming $l$ as $j$, so
  \begin{equation}\label{eq:divT}
    \partial_jT_{kj}[u]=\partial_ku\,(\Delta u-m^2u)=-\partial_ku\,L_mu,\qquad\text{that is,}\quad
    \operatorname{div}T[u]=-(L_mu)\,\nabla u .
  \end{equation}
  Contracting with $\nabla v$ gives
  \begin{equation*}
    \nabla v:T[u]=\partial_ku\,\partial_jv_k\,\partial_ju-\tfrac12(\operatorname{div}v)\big(\abs{\nabla u}^2+m^2u^2\big).
  \end{equation*}
  The first term is at most $\norm{\nabla v}\abs{\nabla u}^2$ and $\abs{\operatorname{div}v}\le d\norm{\nabla v}$, so
  \begin{equation}\label{eq:contract}
    \abs{\nabla v:T[u]}\le\frac{d+2}2\,\norm{\nabla v}\big(\abs{\nabla u}^2+m^2u^2\big).
  \end{equation}

  We now specialize to the potential $u=Y_m*\rho$ of a finite signed measure $\rho$ of finite
  energy. Then we have $\widehat u=\widehat\rho\,(\abs\xi^2+m^2)^{-1}$,
  and Plancherel gives the energy identity
  \begin{equation}\label{eq:energyid}
    \mathcal E_m[\rho]=(2\pi)^{-d}\!\int\frac{\abs{\widehat\rho}^2}{\abs\xi^2+m^2}\,\dd\xi
      =(2\pi)^{-d}\!\int(\abs\xi^2+m^2)\,\abs{\widehat u}^2\,\dd\xi
    =\int\big(\abs{\nabla u}^2+m^2u^2\big)\,\dd x .
  \end{equation}
  To prepare the commutator identity we move the derivative from $T[u]$ to $v$. On a large ball $B_R$,
  \begin{equation*}
    \int_{B_R}\nabla v:T[u]\,\dd x=-\int_{B_R}v_k\,\partial_jT_{kj}[u]\,\dd x+\int_{\partial B_R}v_k\,T_{kj}[u]\,n_j\,\dd S,
  \end{equation*}
  and we show that the boundary term tends to $0$ along a sequence $R\to\infty$.
  For a unit vector $n$, \eqref{eq:T} gives $T[u]n=(\nabla u\cdot n)\,\nabla u-\frac12(\abs{\nabla u}^2+m^2u^2)\,n$, so
  \begin{equation*}
    \Big|\int_{\partial B_R}v_k\,T_{kj}[u]\,n_j\,\dd S\Big|\le\frac32\,\norm v_\infty\int_{\partial B_R}\big(\abs{\nabla u}^2+m^2u^2\big)\,\dd S .
  \end{equation*}
  By \eqref{eq:energyid} the function $\abs{\nabla u}^2+m^2u^2$ is integrable on $\R^d$, so its integral over $\partial B_R$, and with it
  the boundary term, tends to $0$ along a sequence $R\to\infty$.

  For a smooth charge $\rho\in C_c^\infty(\R^d)$ put $u=Y_m*\rho$, so $L_mu=\rho$, and split $v(x)-v(y)$ in \eqref{eq:Im}. As $\nabla Y_m$ is
  odd, $\int\nabla Y_m(x-y)\rho(x)\,\dd x=-\nabla u(y)$, so
  \begin{equation*}
    \iint v(x)\cdot\nabla Y_m(x-y)\,\rho(x)\rho(y)=\int v\cdot\nabla u\,\rho,\qquad
    -\iint v(y)\cdot\nabla Y_m(x-y)\,\rho(x)\rho(y)=\int v\cdot\nabla u\,\rho .
  \end{equation*}
  Adding, and then using $\rho=L_mu$, \eqref{eq:divT} and an integration by parts,
  \begin{equation}\label{eq:step1}
    I_m(\rho)=2\int v_k\,\partial_ku\,L_mu=-2\int v_k\,\partial_jT_{kj}[u]=2\int\nabla v:T[u],
  \end{equation}
  and so $\abs{I_m(\rho)}\le(d+2)\norm{\nabla v}\,\mathcal E_m[\rho]$ by \eqref{eq:contract} and \eqref{eq:energyid}.

  \emph{Step 2.} To expand $I_m(\nu)$, put $f_m(x,y):=(v(x)-v(y))\cdot\nabla Y_m(x-y)$. By \eqref{eq:kernelbd},
  $\abs{f_m(x,y)}\le C\norm{\nabla v}\abs{x-y}^{2-d}$, so every integral below converges. On $\triangle^c$ the measure
  $\mu_N^{\otimes2}$ is $N^{-2}\sum_{i\ne j}\delta_{(x_i,x_j)}$, and $f_m(x,y)=f_m(y,x)$, so
  \begin{equation*}
    I_m(\nu)=\frac1{N^2}\sum_{i\ne j}f_m(x_i,x_j)-\frac2N\sum_i\int f_m(x_i,y)\,\mu(y)\,\dd y+\iint f_m(x,y)\,\mu(x)\mu(y)\,\dd x\,\dd y .
  \end{equation*}
  In the terms containing $v(x_j)$ or $v(y)$ we swap the names of the two variables and use that $\nabla Y_m$ is odd:
  \begin{gather*}
    \sum_{i\ne j}f_m(x_i,x_j)=2\sum_{i\ne j}v(x_i)\cdot\nabla Y_m(x_i-x_j),\qquad
    \iint f_m(x,y)\,\mu(x)\mu(y)\,\dd x\,\dd y=2\int v\cdot\nabla U\,\mu,\\
    \int f_m(x_i,y)\,\mu(y)\,\dd y=v(x_i)\cdot\nabla U(x_i)+\int v\cdot\nabla Y_m(\cdot-x_i)\,\mu .
  \end{gather*}
  Inserting these three identities,
  \begin{multline*}
    I_m(\nu)=\frac2{N^2}\sum_{i\ne j}v(x_i)\cdot\nabla Y_m(x_i-x_j)-\frac2N\sum_iv(x_i)\cdot\nabla U(x_i)\\
    -\frac2N\sum_i\int v\cdot\nabla Y_m(\cdot-x_i)\,\mu+2\int v\cdot\nabla U\,\mu .
  \end{multline*}
  Recall from \eqref{eq:Ri} that $R_i$ is the potential generated by the other particles and the negative background,
  while $u$ is the full fluctuation potential, including particle $i$. Since
  $\nabla R_i(x_i)=\frac1N\sum_{j\ne i}\nabla Y_m(x_i-x_j)-\nabla U(x_i)$ and $u=\frac1N\sum_iY_m(\cdot-x_i)-U$, the
  first two sums combine to $\frac2N\sum_iv(x_i)\cdot\nabla R_i(x_i)$ and the last two to $-2\int v\cdot\nabla u\,\mu$:
  \begin{equation}\label{eq:Inu}
    I_m(\nu)=\frac2N\sum_iv(x_i)\cdot\nabla R_i(x_i)-2\int v\cdot\nabla u\,\mu\,\dd x .
  \end{equation}
  Thus \eqref{eq:Inu} separates the contribution of the particles, each evaluated at its own location in the field of the
  others, from that of the background, and contains no singular self-interaction.

  To pass to the swept charges, note that $Y_m(\cdot-x_i)=N\widetilde u_i+w_i$ by the definition of $w_i$. Summing over $i$,
  \begin{equation}\label{eq:usplit}
    u=\bar u+\frac1N\sum_iw_i.
  \end{equation}
  On $B_{2\eta_i}(x_i)$ every other balayage reproduces $Y_m(\cdot-x_j)$, by \eqref{eq:geom} and \eqref{eq:ext}, so
  \begin{equation}\label{eq:uloc}
    \bar u=R_i+\widetilde u_i\qquad\text{in }B_{2\eta_i}(x_i).
  \end{equation}

  The potential $U$ is bounded (see the end of this step) and $L_mU=\mu$ in $\mathcal D'(\R^d)$, so
  $\Delta U=m^2U-\mu$ is bounded. On a ball $B$, $U$ differs from the Newtonian potential of $(m^2U-\mu)\mathbf 1_B$ by a
  harmonic function, so $U\in C^1(\R^d)\cap W^{2,p}_{\loc}(\R^d)$ for every $p<\infty$ by
  \cite[Lemma~4.1 and Theorem~9.9]{MR1814364}, and $L_mU=\mu$ almost everywhere. Hence
  \begin{equation}\label{eq:Rreg}
    R_i\in C^1\big(B_{r_i}(x_i)\big)\cap W^{2,p}_{\loc}\big(B_{r_i}(x_i)\big),\qquad L_mR_i=-\mu\quad\text{a.e.\ in }B_{r_i}(x_i).
  \end{equation}
  The same holds for $P_i$ in place of $U$, with $L_mP_i=\mu\mathbf 1_{B_{2\eta_i}(x_i)}$. Consequently, on each side of
  $\partial B_i$, $\bar u$ is $C^1$ up to $\partial B_i$ and $W^{2,p}$ near it, and $L_m\bar u=-\mu$ almost everywhere off
  the spheres. The gradient of a
  radial function $\phi(\abs{x-x_i})$ is $\phi'\,n$, so on $\partial B_i$ the inner and outer gradients are
  \begin{equation}\label{eq:onesided}
    \nabla \bar u^{\mathrm{in}}=\nabla R_i+\tfrac1Nh_i'(\eta_i)\,n,\qquad
    \nabla \bar u^{\mathrm{out}}=\nabla R_i+\tfrac1NY_m'(\eta_i)\,n=\nabla \bar u^{\mathrm{in}}-\tfrac{b_i}N\,n .
  \end{equation}

  Finally we bound the potential of $\abs{\bar\nu}$. By \eqref{eq:ext}, $Y_m*\beta_i$ equals $h_i(\abs{\cdot-x_i})\le Y_m(\eta_i)$ in $B_i$ and
  $Y_m(\cdot-x_i)\le Y_m(\eta_i)$ outside, so $Y_m*\beta_i\le Y_m(\eta_i)$ everywhere. Splitting $U(x)$ into the
  integrals over $B_1(x)$ and its complement gives $U\le\norm\mu\,\mathcal V_m(1)+Y_m(1)$. Hence
  $Y_m*\abs{\bar\nu}\le\frac1N\sum_iY_m(\eta_i)+\norm\mu\,\mathcal V_m(1)+Y_m(1)$ is bounded. The total mass of
  $\abs{\bar\nu}$ is at most $2$ by \eqref{eq:massi}, so
  $\iint Y_m(x-y)\,\dd\abs{\bar\nu}(x)\,\dd\abs{\bar\nu}(y)<\infty$, and $\mathcal E_m[\bar\nu]$ is finite.

  \emph{Step 3.} We now prove \eqref{eq:yk-decomp} by comparing the stress integral of the swept fluctuation
  with the expression \eqref{eq:Inu} for $I_m(\nu)$. Unlike in Step~1, $\nabla\bar u$ jumps across the spheres
  $\partial B_i$, so we integrate by parts inside and outside each sphere and keep the interface terms.
  The computation of Step~1 gives \eqref{eq:divT} almost everywhere for $u\in W^{2,p}_{\loc}$ with
  $p\ge2$. By \eqref{eq:divT} and $L_m\bar u=-\mu$,
  $-v_k\,\partial_jT_{kj}[\bar u]=-(v\cdot\nabla \bar u)\,\mu$ inside each $B_i$ and outside all of them. We
  integrate by parts on each region. The boundary terms on large spheres $\partial B_R$ tend to $0$ by Steps~1 and~2.
  Every sphere $\partial B_i$ appears twice, from inside with normal $n$ and from outside with normal $-n$, so
  \begin{equation}\label{eq:ibp}
    \int\nabla v:T[\bar u]=-\int(v\cdot\nabla \bar u)\,\mu-\sum_i\int_{\partial B_i}v\cdot\big(T^{\mathrm{out}}-T^{\mathrm{in}}\big)n\,\dd S ,
  \end{equation}
  where $T^{\mathrm{in}}$ and $T^{\mathrm{out}}$ are computed from the two gradients in \eqref{eq:onesided}.

  To compute the jump on $\partial B_i$, write $a=\nabla \bar u^{\mathrm{in}}$ and $s=b_i/N$, so the outer gradient is $a-s n$. The value of
  $\bar u$ is the same on both sides, so only the gradient terms of $T$ change:
  \begin{align*}
    (T^{\mathrm{out}}-T^{\mathrm{in}})n
     & =\big((a-s n)\cdot n\big)(a-s n)-(a\cdot n)\,a-\tfrac12\big(\abs{a-s n}^2-\abs a^2\big)n \\
     & =\big(-s\,a-s\,(a\cdot n)\,n+s^2n\big)-\tfrac12\big(s^2-2s\,a\cdot n\big)n               \\
     & =-s\,a+\tfrac12s^2n=-\tfrac s2\big(a+(a-s n)\big).
  \end{align*}
  Thus the jump is $-\frac{b_i}N$ times the average of the two gradients. In the original notation,
  \begin{equation}\label{eq:jump}
    \big(T^{\mathrm{out}}-T^{\mathrm{in}}\big)n=-\frac{b_i}N\cdot\frac{\nabla \bar u^{\mathrm{in}}+\nabla \bar u^{\mathrm{out}}}2
    =-\frac{b_i}N\Big(\nabla R_i+\frac1{2N}\big(h_i'(\eta_i)+Y_m'(\eta_i)\big)\,n\Big)\qquad\text{on }\partial B_i,
  \end{equation}
  the second equality by \eqref{eq:onesided}. The part with $\nabla R_i$ comes from the field of the other charges and the
  background. The part with $h_i'+Y_m'$ comes from the self-field of the swept charge. We separate the two
  because the stress integral of $\bar u$ contains the self-interaction of each swept charge, while the commutator
  excludes self-interactions, so the self-field part has to be identified and subtracted.
  Since $b_i\,\dd S=\beta_i$, \eqref{eq:ibp} becomes
  \begin{equation}\label{eq:field-trunc}
    \begin{split}
      2\int\nabla v:T[\bar u]
       & =-2\int(v\cdot\nabla \bar u)\,\mu+\frac2N\sum_i\int_{\partial B_i}v\cdot\nabla R_i\,\dd\beta_i      \\
       & \qquad+\frac1{N^2}\sum_i\big(h_i'(\eta_i)+Y_m'(\eta_i)\big)\int_{\partial B_i}v\cdot n\,\dd\beta_i.
    \end{split}
  \end{equation}

  The potential $\widetilde u_i$ has the same two gradients on $\partial B_i$ without the $\nabla R_i$ term and satisfies
  $L_m\widetilde u_i=0$ off $\partial B_i$, so the computation above gives
  \begin{equation*}
    2\int\nabla v:T[\widetilde u_i]=\frac1{N^2}\big(h_i'(\eta_i)+Y_m'(\eta_i)\big)\int_{\partial B_i}v\cdot n\,\dd\beta_i.
  \end{equation*}
  Summing over $i$ and comparing with the definition of $\mathcal S$ in \eqref{eq:pieces}, the last sum in
  \eqref{eq:field-trunc} is $-\mathcal S$.

  On the background side, \eqref{eq:usplit} gives
  \begin{equation*}
    \int(v\cdot\nabla u)\,\mu=\int(v\cdot\nabla \bar u)\,\mu+\frac1N\sum_i\int_{B_i}(v\cdot\nabla w_i)\,\mu .
  \end{equation*}
  Subtract \eqref{eq:field-trunc} from \eqref{eq:Inu} and replace the last sum of \eqref{eq:field-trunc} by $-\mathcal S$. The
  integrals of $(v\cdot\nabla \bar u)\mu$ cancel, and
  \begin{equation}\label{eq:diff}
    I_m(\nu)-2\int\nabla v:T[\bar u]
    =\frac2N\sum_i\Big(v(x_i)\cdot\nabla R_i(x_i)-\int_{\partial B_i}v\cdot\nabla R_i\,\dd\beta_i-\int_{B_i}(v\cdot\nabla w_i)\,\mu\Big)+\mathcal S .
  \end{equation}

  We want $v$ to enter the remaining terms only through the differences $v-v(x_i)$, since these are bounded by
  $\norm{\nabla v}$ times the radius. It remains to compare the sphere integral $\int_{\partial B_i}v\cdot\nabla R_i\,\dd\beta_i$ with the point evaluation
  $v(x_i)\cdot\nabla R_i(x_i)$. For an $L_m$-harmonic function the mean-value identity \eqref{eq:mv} would make
  $\int_{\partial B_i}\nabla R_i\,\dd\beta_i$ equal to $\nabla R_i(x_i)$. Here $L_mR_i=-\mu$, so we first add the potential
  $P_i$ of the background near $x_i$. By \eqref{eq:Rreg}, $L_m(R_i+P_i)=0$ weakly in $B_{2\eta_i}(x_i)$, so $R_i+P_i$ is
  smooth there \cite[Corollary~8.11]{MR1814364}. The identity \eqref{eq:mv} at $x_i$, applied to
  $\psi=\partial_k(R_i+P_i)$, gives
  \begin{equation*}
    \int_{\partial B_i}\nabla(R_i+P_i)\,\dd\beta_i=\nabla(R_i+P_i)(x_i).
  \end{equation*}
  For $P_i$ itself, $\nabla P_i=\int_{B_{2\eta_i}(x_i)}\nabla Y_m(\cdot-y)\,\mu(y)\,\dd y$, and $\nabla Y_m$ is odd, so
  \begin{equation*}
    \int_{\partial B_i}\nabla P_i\,\dd\beta_i-\nabla P_i(x_i)
    =\int_{B_{2\eta_i}(x_i)}\nabla\big(Y_m(\cdot-x_i)-Y_m*\beta_i\big)\,\mu\,\dd y=\int_{B_i}\mu\,\nabla w_i .
  \end{equation*}
  Subtracting the two identities and splitting $v=v(x_i)+(v-v(x_i))$,
  \begin{equation*}
    \int_{\partial B_i}v\cdot\nabla R_i\,\dd\beta_i
    =v(x_i)\cdot\nabla R_i(x_i)-\int_{B_i}\big(v(x_i)\cdot\nabla w_i\big)\,\mu+\int_{\partial B_i}(v-v(x_i))\cdot\nabla R_i\,\dd\beta_i.
  \end{equation*}
  In \eqref{eq:diff} the terms $v(x_i)\cdot\nabla R_i(x_i)$ cancel, and the two integrals against $\mu$ combine, leaving
  \begin{align*}
     & -\frac2N\sum_i\int_{\partial B_i}(v-v(x_i))\cdot\nabla R_i\,\dd\beta_i
    -\frac2N\sum_i\int_{B_i}\big((v-v(x_i))\cdot\nabla w_i\big)\,\mu+\mathcal S \\
     & \qquad=\mathcal F+\mathcal B+\mathcal S .
  \end{align*}
  This is \eqref{eq:yk-decomp}. The point values of $v$ have cancelled, and $\mathcal F$ and $\mathcal B$ contain
  $v$ only through $v-v(x_i)$ on $\overline{B_i}$. The Lipschitz bound on $v$ then gains a factor of the radius $\eta_i$
  in Steps~4 and~5.

  \emph{Step 4.} We bound the stress integral and $\mathcal S$ by the energies of the swept charges, and
  $\mathcal B$ by the integral of $Y_m$ over the sweeping balls. All bounds are uniform in $m$.
  By \eqref{eq:contract} and \eqref{eq:energyid},
  \begin{equation*}
    \Big|2\int\nabla v:T[\bar u]\Big|\le(d+2)\norm{\nabla v}\int\big(\abs{\nabla \bar u}^2+m^2\bar u^2\big)
    =(d+2)\norm{\nabla v}\,\mathcal E_m[\bar\nu].
  \end{equation*}

  For the self-field term, $Y_m*\beta_i=Y_m(\eta_i)$ on $\partial B_i$, so \eqref{eq:massi} gives
  \begin{equation}\label{eq:selfenergy}
    \mathcal E_m[\beta_i]=\int_{\partial B_i}Y_m*\beta_i\,\dd\beta_i=Y_m(\eta_i)\,\beta_i(\partial B_i)\le Y_m(\eta_i),
  \end{equation}
  and \eqref{eq:contract}, \eqref{eq:energyid} with $\rho=\beta_i/N$, and \eqref{eq:selfenergy} give
  \begin{equation*}
    2\Big|\int\nabla v:T[\widetilde u_i]\Big|\le(d+2)\norm{\nabla v}\,\frac{\mathcal E_m[\beta_i]}{N^2}
    \le(d+2)\norm{\nabla v}\,\frac{Y_m(\eta_i)}{N^2}.
  \end{equation*}
  Summing over $i$ gives $\abs{\mathcal S}\le(d+2)\norm{\nabla v}\frac1{N^2}\sum_iY_m(\eta_i)$.

  For the background term, $\abs{v-v(x_i)}\le\norm{\nabla v}\abs{x-x_i}$ gives a factor $\abs{x-x_i}$ that
  compensates the extra singularity of $\nabla w_i$. Using the radial monotonicity of $Y_m$ and $h_i$ and the radial
  equation for $h_i$, we show
  \begin{equation}\label{eq:wgrad}
    \int_{B_i}\abs{x-x_i}\,\abs{\nabla w_i}\,\dd x\le C\,\mathcal V_m(\eta_i),\qquad C=C(d).
  \end{equation}
  In $B_i$, $w_i=Y_m(\abs{\cdot-x_i})-h_i(\abs{\cdot-x_i})$, so $\abs{\nabla w_i}\le-Y_m'+h_i'$, with $h_i'\ge0$ as shown
  next. The radial equation $(r^{d-1}h_i')'=m^2r^{d-1}h_i\ge0$ shows that $r^{d-1}h_i'(r)$ is nondecreasing, and it
  vanishes at $r=0$, so $0\le r^{d-1}h_i'(r)\le\eta_i^{d-1}h_i'(\eta_i)\le\eta_i^{d-1}b_i$, since $Y_m'<0$. In polar
  coordinates, integrating by parts and using $r^dY_m(r)\to0$ as $r\to0$,
  \begin{equation*}
    \int_{B_i}\abs{x-x_i}\big(-Y_m'\big)=d\,\omega_d\int_0^{\eta_i}r^d\big(-Y_m'(r)\big)\,\dd r
    =-d\,\omega_d\eta_i^dY_m(\eta_i)+d\,\mathcal V_m(\eta_i)\le d\,\mathcal V_m(\eta_i),
  \end{equation*}
  and by \eqref{eq:massi} and \eqref{eq:kappaV},
  \begin{equation*}
    \int_{B_i}\abs{x-x_i}\,h_i'=d\,\omega_d\int_0^{\eta_i}r^dh_i'(r)\,\dd r\le\frac{\eta_i^2}2\,b_i\,\abs{\partial B_i}
    \le\frac{C_d}2\,\eta_i^2\kappa_m(\eta_i)\le C\,\mathcal V_m(\eta_i).
  \end{equation*}
  This proves \eqref{eq:wgrad}. Since $\abs{v-v(x_i)}\le\norm{\nabla v}\abs{x-x_i}$,
  \begin{equation*}
    \abs{\mathcal B}\le\frac CN\norm{\nabla v}\norm\mu\sum_i\mathcal V_m(\eta_i)\le\frac C{N^2}\norm{\nabla v}\sum_i\frac{\mathcal V_m(\eta_i)}{\eta_i^d},
  \end{equation*}
  where the second inequality uses $\norm\mu=(N\lambda^d)^{-1}\le(N\eta_i^d)^{-1}$, which holds since
  $\eta_i\le\lambda/4$.

  \emph{Step 5.} Put $Q_i:=\max_{\partial B_i}\abs{\nabla R_i}$. On $\partial B_i$,
  $\abs{v-v(x_i)}\le\norm{\nabla v}\eta_i$, so by \eqref{eq:massi} the contribution of particle $i$ to $\mathcal F$ satisfies
  \begin{equation}\label{eq:forcei}
    \frac2N\Big|\int_{\partial B_i}(v-v(x_i))\cdot\nabla R_i\,\dd\beta_i\Big|
    \le\frac2N\norm{\nabla v}\,\eta_i\,Q_i\,\beta_i(\partial B_i)\le\frac{2C_d}N\norm{\nabla v}\,\eta_i\,\kappa_m(\eta_i)\,Q_i .
  \end{equation}

  By \eqref{eq:uloc},
  $\abs{\nabla R_i}^2\le2\abs{\nabla \bar u}^2+2\abs{\nabla\widetilde u_i}^2$ on $B_{2\eta_i}(x_i)$. These balls are
  disjoint, so \eqref{eq:energyid} and \eqref{eq:selfenergy} give
  \begin{equation}\label{eq:Dsum}
    \sum_i\int_{B_{2\eta_i}(x_i)}\abs{\nabla R_i}^2\le2\,\mathcal E_m[\bar\nu]+\frac2{N^2}\sum_iY_m(\eta_i)=2\,\mathcal W_m .
  \end{equation}

  To estimate $\mathcal F$ we control $Q_i$ by the local $L^2$ norm of $\nabla R_i$, which \eqref{eq:Dsum} controls by the
  energy, through a subharmonicity argument whose constants do not depend on $m$. The mass term in Bochner's
  identity below has a favorable sign, and this is where the uniformity comes from.

  Write $\nabla R_i=\nabla(R_i+P_i)-\nabla P_i$ on $B_{2\eta_i}(x_i)$. For $z$ in this ball,
  $B_{2\eta_i}(x_i)\subset B_{4\eta_i}(z)$, so \eqref{eq:kernelbd} gives
  \begin{equation*}
    \abs{\nabla P_i(z)}\le\norm\mu\int_{B_{4\eta_i}(z)}C\abs{z-y}^{1-d}\,\dd y\le C\norm\mu\,\eta_i .
  \end{equation*}
  Let $\phi$ be a smooth function with $\Delta\phi=m^2\phi$, such as $R_i+P_i$ on $B_{2\eta_i}(x_i)$. Bochner's
  identity, with $\abs{\nabla^2\phi}$ the Hilbert--Schmidt norm, reads
  \begin{equation*}
    \Delta\abs{\nabla\phi}^2=2\abs{\nabla^2\phi}^2+2\nabla\phi\cdot\nabla\Delta\phi=2\abs{\nabla^2\phi}^2+2m^2\abs{\nabla\phi}^2 .
  \end{equation*}
  For $a>0$ put $f:=(\abs{\nabla\phi}^2+a^2)^{1/2}$. Using $\abs{\nabla\abs{\nabla\phi}^2}\le2\abs{\nabla\phi}\abs{\nabla^2\phi}
    \le2f\abs{\nabla^2\phi}$ and dropping $2m^2\abs{\nabla\phi}^2\ge0$,
  \begin{equation*}
    \Delta f=\frac{\Delta\abs{\nabla\phi}^2}{2f}-\frac{\abs{\nabla\abs{\nabla\phi}^2}^2}{4f^3}
    \ge\frac{\abs{\nabla^2\phi}^2}f-\frac{\abs{\nabla^2\phi}^2}f=0 ,
  \end{equation*}
  so $f$ is subharmonic. Fix $y\in\partial B_i$, so that $B_{\eta_i}(y)\subset B_{2\eta_i}(x_i)$. The mean value
  inequality \cite[Theorem~2.1]{MR1814364} on $B_r(y)$ with $r<\eta_i$ and Cauchy--Schwarz give
  $f(y)\le\big(\fint_{B_r(y)}f^2\big)^{1/2}$. We
  let $r\to\eta_i$, which is allowed since $\nabla R_i$ is continuous on $\overline{B_{2\eta_i}(x_i)}$ and $\nabla P_i$ is
  bounded, then $a\to0$, take $\phi=R_i+P_i$, and use Minkowski's inequality and the bound on $\nabla P_i$:
  \begin{equation*}
    \abs{\nabla R_i(y)}\le\abs{\nabla\phi(y)}+C\norm\mu\eta_i
    \le\Big(\fint_{B_{\eta_i}(y)}\abs{\nabla R_i}^2\Big)^{1/2}+2C\norm\mu\eta_i .
  \end{equation*}
  Enlarging $B_{\eta_i}(y)$ to $B_{2\eta_i}(x_i)$ and taking the maximum over $y\in\partial B_i$, with a new $C=C(d)$,
  \begin{equation}\label{eq:Mi}
    Q_i\le\Big(\frac1{\omega_d\eta_i^d}\int_{B_{2\eta_i}(x_i)}\abs{\nabla R_i}^2\Big)^{1/2}+C\norm\mu\,\eta_i .
  \end{equation}

  \emph{Step 6.} Summing \eqref{eq:forcei} over $i$ and inserting \eqref{eq:Mi} gives
  \begin{equation*}
    \abs{\mathcal F}\le\frac{2C_d}N\norm{\nabla v}\Big(\sum_i\frac{\eta_i^{1-d/2}\kappa_m(\eta_i)}{\omega_d^{1/2}}
    \Big(\int_{B_{2\eta_i}(x_i)}\abs{\nabla R_i}^2\Big)^{1/2}+C\norm\mu\sum_i\eta_i^2\kappa_m(\eta_i)\Big).
  \end{equation*}
  By Young's inequality, for each $i$,
  \begin{equation*}
    \frac1N\,\eta_i^{1-d/2}\kappa_m(\eta_i)\Big(\int_{B_{2\eta_i}(x_i)}\abs{\nabla R_i}^2\Big)^{1/2}
    \le\frac12\int_{B_{2\eta_i}(x_i)}\abs{\nabla R_i}^2+\frac1{2N^2}\,\eta_i^{2-d}\kappa_m(\eta_i)^2 .
  \end{equation*}
  The first terms sum to at most $\mathcal W_m$ by \eqref{eq:Dsum}. Since $\kappa_m\le1$, \eqref{eq:kappaV} gives
  $\eta_i^{2-d}\kappa_m(\eta_i)^2\le C\eta_i^{-d}\mathcal V_m(\eta_i)$, and with $\norm\mu\le(N\eta_i^d)^{-1}$ also
  $\frac{\norm\mu}N\eta_i^2\kappa_m(\eta_i)\le\frac C{N^2}\eta_i^{-d}\mathcal V_m(\eta_i)$. Hence
  \begin{equation*}
    \abs{\mathcal F}\le C\norm{\nabla v}\Big(\mathcal W_m+\frac1{N^2}\sum_i\frac{\mathcal V_m(\eta_i)}{\eta_i^d}\Big).
  \end{equation*}

  Finally, by Step~4 the stress integral and $\mathcal S$ together are at most
  $(d+2)\norm{\nabla v}\big(\mathcal E_m[\bar\nu]+\frac1{N^2}\sum_iY_m(\eta_i)\big)=(d+2)\norm{\nabla v}\,\mathcal W_m$.
  Adding the bounds on $\mathcal B$ and $\mathcal F$ and using \eqref{eq:yk-decomp} gives \eqref{eq:yk-bound}.
\end{proof}

\subsection{Proof of Proposition~\ref{prop:bal}}
\label{subsec:prop_balayage}
\begin{proof}[Proof of Proposition~\ref{prop:bal}]
  Let $\varphi\in C_c^{\infty}(\R^{d})$. The function $\widetilde Y_m$ is $L_m$-harmonic in $B_\eta$ (where
  it is $h_m$) and in $\R^d\setminus\overline{B_\eta}$ (where it is $Y_m$), and is $C^2$ up to $\partial B_\eta$ from
  each side. Green's second identity on the two regions, with outward normals $n$ and $-n$ on $\partial B_\eta$, leaves
  only boundary terms. The terms with $\partial_n\varphi$ cancel because $\widetilde Y_m$ is continuous, and the radial
  derivatives of $\widetilde Y_m$ from inside and outside are $h_m'(\eta)$ and $Y_m'(\eta)$, so
  \begin{equation*}
    \langle\beta_m,\varphi\rangle=\int_{\R^{d}}\widetilde{Y}_m\,L_m\varphi
    =\int_{\partial B_\eta}\big(h_m'(\eta)-Y_m'(\eta)\big)\varphi\,\dd S .
  \end{equation*}
  Hence $\beta_m=(h_m'(\eta)-Y_m'(\eta))\,\dd S$.

  By Lemma~\ref{lem:dirichlet},
  $h_m'(\eta)\ge0$, and \eqref{eq:heatrep} with $\partial_rp_t=-\frac r{2t}p_t$ gives
  \begin{equation*}
    Y_m'(\eta)=-\frac\eta2\int_0^\infty e^{-m^2t}\,t^{-1}p_t(\eta)\,\dd t<0 .
  \end{equation*}
  Therefore $h_m'(\eta)-Y_m'(\eta)>0$, and $\beta_m$ is a nonnegative measure, uniform on $\partial B_\eta$.

  The function $\widetilde{Y}_m$ is bounded, since it equals $h_m\in C(\overline{B_\eta})$ on $B_\eta$ and
  the bounded $Y_m$ outside. The function $Y_m*\beta_m$ is the convolution of the tempered distribution $Y_m$ with the
  compactly supported measure $\beta_m$. As $L_m Y_m=\delta_0$, $L_m(Y_m*\beta_m)=\beta_m=L_m\widetilde{Y}_m$, so
  $q:=Y_m*\beta_m-\widetilde{Y}_m$ satisfies $(\abs{\xi}^{2}+m^{2})\widehat q=0$. Also $q\to0$ at infinity, because
  $\widetilde{Y}_m=Y_m\to0$ and $\abs{(Y_m*\beta_m)(x)}\le\beta_m(\partial B_\eta)\sup_{y\in\partial B_\eta}Y_m(x-y)\to0$.
  If $m>0$ the symbol never vanishes, so $q=0$. If $m=0$, $\abs{\xi}^{2}\widehat q=0$ makes $q$ a polynomial, and the
  decay forces $q=0$. Thus $Y_m*\beta_m=\widetilde{Y}_m$. It equals $Y_m$ outside $B_\eta$ and $h_m$ inside, where
  $L_mh_m=0$ and $h_m\le Y_m(\eta)\le Y_m$. This is \eqref{eq:ext}.

  Item~3 follows from this identity, which gives $w_m=Y_m-\widetilde{Y}_m$. It vanishes outside $B_\eta$ and on $\partial B_\eta$ (both terms
  equal $Y_m(\eta)$), so $\supp w_m\subseteq\overline{B_\eta}$. Inside, $L_m w_m=\delta_0-\beta_m=\delta_0$ in
  $\mathcal D'(B_\eta)$, and $w_m=Y_m-h_m\ge Y_m-Y_m(\eta)\ge0$ since $Y_m\ge Y_m(\eta)$ on $B_\eta$. Thus $w_m$
  is the Dirichlet Green function of $L_m$ in $B_\eta$ with pole at $0$, and the sweeping subtracts it from the
  fundamental solution $Y_m$.

  Let $\psi\in C^{2}(\overline{B_\eta})$ and extend it to $C_c^{2}(\R^{d})$, which changes neither side of
  \eqref{eq:mv} as $\beta_m,w_m$ are supported in $\overline{B_\eta}$. With $\widetilde{Y}_m=Y_m-w_m$ and $L_m$
  symmetric,
  \begin{equation*}
    \langle\beta_m,\psi\rangle=\int_{\R^{d}}\widetilde{Y}_m\,L_m\psi=\int_{\R^{d}}Y_m\,L_m\psi-\int_{B_\eta}w_m\,L_m\psi
    =\psi(0)-\int_{B_\eta}w_m\,L_m\psi ,
  \end{equation*}
  the last step by $L_m Y_m=\delta_0$.

  Setting $\psi\equiv1$ (so $L_m\psi=m^{2}$) in \eqref{eq:mv} gives
  $\beta_m(\partial B_\eta)=1-m^{2}\int_{B_\eta}w_m$, so $0<\beta_m(\partial B_\eta)\le1$ because $w_m\ge0$ and
  the density $h_m'(\eta)-Y_m'(\eta)$ is positive.

  For the upper bound let
  \begin{equation*}
    \phi_m(r):=\Gamma(d/2)\sum_{k\ge0}\frac{(mr/2)^{2k}}{k!\,\Gamma(k+d/2)} .
  \end{equation*}
  Since $\Delta\abs x^{2k}=2k(2k+d-2)\abs x^{2k-2}$, the coefficients $c_k$ of $r^{2k}$ satisfy
  $2k(2k+d-2)c_k=m^2c_{k-1}$, so $\phi_m(\abs x)$ is smooth with $L_m\phi_m=0$ and $\phi_m(0)=1$. Since $\phi_m$ is
  constant on $\partial B_\eta$, \eqref{eq:mv} with $\psi=\phi_m(\abs\cdot)$ gives $\beta_m(\partial B_\eta)\,\phi_m(\eta)=1$.
  Keeping the first two terms of the series, $\phi_m(\eta)\ge1+\frac{(m\eta)^2}{2d}$, so
  \begin{equation*}
    \beta_m(\partial B_\eta)=\frac1{\phi_m(\eta)}\le\frac{2d}{2d+(m\eta)^2}\le2d\,\kappa_m(\eta).
  \end{equation*}
  This is \eqref{eq:mass} with $C_d=2d$.
\end{proof}

\section{The commutator estimate for K\"all\'en--Lehmann kernels}\label{sec:superposition}

The commutator $I_g$ is linear in the kernel, so we integrate the bound of Theorem~\ref{thm:yukawa_commutator} against
$\varrho_0$. This is where its uniformity in $m$ and the explicit screening weights in its error term are
used. Throughout this section $g$ is a regular K\"all\'en--Lehmann kernel
with measure $\varrho_0$ (Definition~\ref{def:adm}), and the points, $\mu$ and $v$ are as in
Theorem~\ref{thm:yukawa_commutator}.

The swept fluctuation $\bar\nu$ depends on $m$ through $\beta_i$. We set
\begin{equation}\label{eq:Fsup}
  \mathcal W:=\int_{[0,\infty)}\mathcal W_m\,\varrho_0(\dd m)
  =\int_{[0,\infty)}\mathcal E_m[\bar\nu]\,\varrho_0(\dd m)+\frac1{N^2}\sum_ig(\eta_i),
\end{equation}
the equality by \eqref{eq:super} and Tonelli's theorem, which applies because $m\mapsto\mathcal W_m$ is
continuous, as we check at the start of the proof of Theorem~\ref{thm:kl_commutator}. Both terms are nonnegative, by \eqref{eq:energyid}.

\begin{theorem}\label{thm:kl_commutator}
  Assume $\lambda\le1$. There is $C=C(d,c_\star)$ such that
  \begin{equation}\label{eq:kl}
    \abs{I_g(v,X_N,\mu)}\le C\norm{\nabla v}\,\mathcal W.
  \end{equation}
\end{theorem}

In the proof, $\mathcal W_m$ integrates to
$\mathcal W$, the error term of \eqref{eq:yk-bound} integrates to $\frac1{N^2}\sum_i\eta_i^{-d}G(\eta_i)$, and
\eqref{eq:A3} bounds the latter by the self-energies $\frac1{N^2}\sum_ig(\eta_i)$, which are part of $\mathcal W$. We first establish
absolute integrability of the commutator integrand jointly in the spatial variables and the mass, which justifies
exchanging the integrals by Fubini's theorem. Near the diagonal the Lipschitz difference $v(x)-v(y)$ gives a factor
$\abs{x-y}$, and away from it we use that $v$ is bounded and a bound on $\nabla Y_m$ integrable in the mass.
\begin{enumerate}[\itshape Step 1.]
  \item Bounds on $\nabla Y_m$ with weights integrable against $\varrho_0$ give $\int_{B_1}\abs z\abs{\nabla g}\le d\,G(1)$ and
        $\abs{\nabla g}\le C_{\varrho_0}$ on $\{\abs z\ge1\}$.
  \item By Step~1 the integrand of $I_g$ is absolutely integrable in $(x,y,m)$, and Fubini's theorem gives
        $I_g(v,X_N,\mu)=\int I_m(\nu)\,\varrho_0(\dd m)$.
  \item Integrating against $\varrho_0$ turns $Y_m(\eta)$ into $g(\eta)$ and $\mathcal V_m(\eta)$ into $G(\eta)$.
  \item By Step~2 we may integrate \eqref{eq:yk-bound} against $\varrho_0$. This gives $\mathcal W$ plus
        $\frac1{N^2}\sum_i\eta_i^{-d}G(\eta_i)$. Every $\eta_i$ is at most $1$, so \eqref{eq:A3} bounds the latter by
        $\frac1{c_\star N^2}\sum_ig(\eta_i)\le\frac{\mathcal W}{c_\star}$, which gives \eqref{eq:kl}.
\end{enumerate}

\begin{proof}
  We first check that the quantities integrated against $\varrho_0$ in this proof and in \eqref{eq:Fsup} are continuous, hence measurable, in $m$. To see this, let $\phi_m$ be as in the proof of Proposition~\ref{prop:bal}. By uniqueness in Lemma~\ref{lem:dirichlet}, $h_m(r)=Y_m(\eta)\,\phi_m(r)/\phi_m(\eta)$.
  The series for $\phi_m$, $Y_m(\eta)$ and $Y_m'(\eta)$ are continuous in $m\ge0$, the last two by \eqref{eq:heatrep}, hence so are
  $h_m'(\eta)$ and $\beta_m=(h_m'(\eta)-Y_m'(\eta))\,\dd S$. The expansion of $\mathcal E_m[\bar\nu]$ in the proof of
  Lemma~\ref{lem:coerc} writes it in terms of $Y_m(x_i-x_j)$, $Y_m(\eta_i)$, $\beta_i(\partial B_i)$,
  $U(x_i)=\int Y_m(x_i-y)\mu(y)\,\dd y$, $\iint Y_m(x-y)\mu(x)\mu(y)\,\dd x\,\dd y$ and $\int_{B_i}w_i\mu$. By
  \eqref{eq:heatrep}, $Y_m(x)$ is continuous in $m$ for $x\ne0$, and hence so is
  $w_i=Y_m(\cdot-x_i)-h_i(\abs{\cdot-x_i})$. As $0\le w_i\le Y_m\le Y_0$, dominated convergence with the integrable
  majorants $Y_0(x_i-\cdot)\mu$, $Y_0(x-y)\mu(x)\mu(y)$ and $Y_0(\cdot-x_i)\mu$ shows that each of these quantities, and
  hence $\mathcal W_m$, is continuous in $m$.

  \emph{Step 1.} Since $Y_m$ is
  radial and decreasing, $\abs{\nabla Y_m(z)}=-Y_m'(\abs z)$. In polar coordinates, integrating by parts and using
  $r^dY_m(r)\le Cr^2\to0$ as $r\to0$,
  \begin{equation*}
    \int_{B_1}\abs z\,\abs{\nabla Y_m(z)}\,\dd z=d\,\omega_d\int_0^1r^d\big(-Y_m'(r)\big)\,\dd r
    =-d\,\omega_d\,Y_m(1)+d^2\omega_d\int_0^1r^{d-1}Y_m(r)\,\dd r\le d\,\mathcal V_m(1).
  \end{equation*}

  For the far bound let $\abs z\ge1$. The bound $\abs{\nabla p_t(z)}\le Ct^{-(d+1)/2}e^{-\abs z^2/(8t)}$ behind
  \eqref{eq:kernelbd} is at most
  $C\min\{1,t^{-2}\}$, because $t^{-(d+1)/2}e^{-1/(8t)}$ is bounded and $d\ge3$. Inserting this in \eqref{eq:heatrep},
  \begin{equation*}
    \abs{\nabla Y_m(z)}\le C\int_0^\infty e^{-m^2t}\min\{1,t^{-2}\}\,\dd t\le C\min\Big\{2,\frac1{m^2}\Big\}\le\frac{4C}{1+m^2}
    \qquad(\abs z\ge1).
  \end{equation*}
  The same computation for $\abs z\ge a$ gives $C_a(1+m^2)^{-1}$ for any $a>0$.

  Since $\int(1+m^2)^{-1}\varrho_0<\infty$, we may differentiate $g=\int Y_m\varrho_0$ under the integral away from the origin, so $\nabla g=\int\nabla Y_m\,\varrho_0$. By
  \eqref{eq:Yupper}, $\mathcal V_m(1)\le C(1+m^2)^{-1}$, so $\int\mathcal V_m(1)\varrho_0=G(1)<\infty$. Every
  $\nabla Y_m(z)$ is a nonpositive multiple of $z/\abs z$, so $\abs{\nabla g}=\int\abs{\nabla Y_m}\varrho_0$. By the two bounds
  above,
  \begin{equation*}
    \int_{B_1}\abs z\abs{\nabla g}\le d\,G(1),\qquad
    \abs{\nabla g}\le C_{\varrho_0}:=4C\int(1+m^2)^{-1}\varrho_0\quad\text{on }\{\abs z\ge1\}.
  \end{equation*}

  \emph{Step 2.} For Fubini's theorem, take $f_m$ as in Step~2 of the proof of Theorem~\ref{thm:yukawa_commutator}. Then
  \begin{equation*}
    \abs{f_m(x,y)}\le
    \begin{cases}
      \norm{\nabla v}\,\abs{x-y}\,\abs{\nabla Y_m(x-y)}, & \abs{x-y}<1,   \\
      2\norm v_\infty\,\abs{\nabla Y_m(x-y)},            & \abs{x-y}\ge1.
    \end{cases}
  \end{equation*}
  By Step~1, on $\{\abs{x-y}<1\}$ each of the two atom--$\mu$ parts and the
  $\mu\otimes\mu$ part is at most $\norm{\nabla v}\norm\mu\,d\,G(1)$. On $\{\abs{x-y}\ge1\}$ we have
  $\abs{\nabla g}\le C_{\varrho_0}$, and
  $(\mu_N+\mu)^{\otimes2}$ has mass $4$. Hence
  \begin{multline*}
    \int_{\triangle^c}\!\int\abs{f_m(x,y)}\,\varrho_0(\dd m)\,\dd(\mu_N+\mu)^{\otimes2}\\
    \le\norm{\nabla v}\Big(\frac1{N^2}\sum_{\substack{i\ne j\\\abs{x_i-x_j}<1}}\abs{x_i-x_j}\abs{\nabla g(x_i-x_j)}+3d\norm\mu G(1)\Big)
    +8\norm v_\infty C_{\varrho_0},
  \end{multline*}
  which is finite, and Fubini gives
  \begin{equation}\label{eq:Isup}
    I_g(v,X_N,\mu)=\int_{[0,\infty)}I_m(\nu)\,\varrho_0(\dd m).
  \end{equation}

  \emph{Step 3.} By \eqref{eq:super} at $\abs x=\eta$ and by Tonelli,
  \begin{equation}\label{eq:dict}
    \int Y_m(\eta)\,\varrho_0(\dd m)=g(\eta),\qquad\int\mathcal V_m(\eta)\,\varrho_0(\dd m)=\int_{B_\eta}\int Y_m\,\varrho_0\,\dd x=G(\eta).
  \end{equation}

  \emph{Step 4.} By \eqref{eq:Isup}, $\abs{I_g}$ is at most the integral of \eqref{eq:yk-bound} against $\varrho_0$. By
  \eqref{eq:Fsup}, $\int\mathcal W_m\,\varrho_0=\mathcal W$, and by \eqref{eq:dict}, $\int\mathcal V_m(\eta_i)\,\varrho_0=G(\eta_i)$.
  Every $\eta_i$ satisfies $\eta_i\le\lambda/4\le1$, so
  \eqref{eq:A3} gives $\eta_i^{-d}G(\eta_i)\le g(\eta_i)/c_\star$, and
  \begin{equation*}
    \int\frac1{N^2}\sum_i\frac{\mathcal V_m(\eta_i)}{\eta_i^d}\,\varrho_0(\dd m)=\frac1{N^2}\sum_i\frac{G(\eta_i)}{\eta_i^d}
    \le\frac1{c_\star N^2}\sum_ig(\eta_i)\le\frac{\mathcal W}{c_\star}.
  \end{equation*}
  This gives \eqref{eq:kl} with $C=C(d)(1+c_\star^{-1})$.

\end{proof}

\section{Coercivity and the mean-field limit}\label{sec:mfl}

Throughout this section $g$ is a regular K\"all\'en--Lehmann kernel. The commutator estimate of
Theorem~\ref{thm:kl_commutator} is expressed in terms of the swept energy $\int\mathcal E_m[\bar\nu]\,\varrho_0$ and its self-energy
allowance $\frac1{N^2}\sum_ig(\eta_i)$, that is, in terms of $\mathcal W$, and not in terms of the modulated energy $F_g$
itself. To close a Gronwall argument we need a bound by $F_g$. This is not automatic. The modulated energy
excludes the self-interactions and may be negative, while $\mathcal W$ contains the self-energies created by the
sweeping. Lemma~\ref{lem:coerc} shows that the original modulated
energy controls both the excess interaction of close pairs and $\mathcal W$, up to a small finite-$N$ error. With
Theorem~\ref{thm:kl_commutator} this proves Theorem~\ref{thm:main}.

The argument follows the modulated-energy method of Serfaty \cite{Ser20} and of Rosenzweig and Serfaty
\cite{rosenzweig2025sharp}, in which the excess interaction of nearby particles pays for the self-energies created by
regularization. For K\"all\'en--Lehmann kernels there are two difficulties. There is no ready-made regularization, and
the kernel is not homogeneous. The Yukawa balayage of Section~\ref{sec:yukawa} handles the first, and the reverse
density bound \eqref{eq:A3} handles the second. The comparison of scales needed for the self-energies fails for the
individual $Y_m$ and holds only after integration over $m$.

\begin{lemma}[Coercivity]\label{lem:coerc}
  Let $X_N$ and $\mu$ be as in Definition~\ref{def:trunc} with $\lambda\le1$, and let $F:=F_g(X_N,\mu)$. With
  $C_\star:=\frac{4^d}{\omega_dc_\star}$ and $C=C(d)$,
  \begin{equation}\label{eq:coerc}
    \frac1{N^2}\sum_i\big(g(r_i)-g(\lambda)\big)_+\le2F+C\norm\mu\,G(2\lambda),
  \end{equation}
  and
  \begin{equation}\label{eq:Gbound}
    \mathcal W\le(2+4C_\star)\,F+C(1+C_\star)\norm\mu\,G(2\lambda).
  \end{equation}
  In particular $F\ge-C\norm\mu\,G(2\lambda)$.
\end{lemma}

\begin{proof}
  We use the notation of the proof of Theorem~\ref{thm:yukawa_commutator}.

  We bound $\int_{\triangle^c}Y_m\,\dd\nu\otimes\nu$ from below with a smoothed kernel. Let $\beta_m^\lambda$ be the balayage of $\delta_0$ onto $\partial B_\lambda$ and $K_m:=Y_m*\beta_m^\lambda*\beta_m^\lambda$.
  The kernel $K_m$ is the interaction of two charges swept onto spheres of radius $\lambda$. Unlike in
  Section~\ref{sec:yukawa}, the radius is the same for all particles.
  By Proposition~\ref{prop:bal} and Lemma~\ref{lem:dirichlet}, $Y_m*\beta_m^\lambda=\widetilde Y_m\le\min\{Y_m,\,Y_m(\lambda)\}$
  and $\beta_m^\lambda(\partial B_\lambda)\le1$, so $0\le K_m=\widetilde Y_m*\beta_m^\lambda\le\min\{Y_m,\,Y_m(\lambda)\}$. Also $K_m=Y_m$ outside $B_{2\lambda}$, because there $\widetilde Y_m(\cdot-y)=Y_m(\cdot-y)$ for $y\in\partial B_\lambda$ and
  $Y_m*\beta_m^\lambda=Y_m$ outside $B_\lambda$.

  As
  $\beta_m^\lambda$ is radial, $\iint K_m(x-y)\,\dd\nu(x)\,\dd\nu(y)=\mathcal E_m[\beta_m^\lambda*\nu]\ge0$ by
  \eqref{eq:energyid}. The diagonal term $N^{-2}\sum_iK_m(0)$ lies between $0$ and $N^{-1}Y_m(\lambda)$, so subtracting it costs at
  most $Y_m(\lambda)/N$, and
  \begin{align*}
    \int_{\triangle^c}Y_m\,\dd\nu\otimes\nu
     & =\int_{\triangle^c}(Y_m-K_m)\,\dd\nu\otimes\nu+\iint K_m\,\dd\nu\otimes\nu-\frac1{N^2}\sum_iK_m(0) \\
     & \ge\int_{\triangle^c}(Y_m-K_m)\,\dd\nu\otimes\nu-\frac{Y_m(\lambda)}N .
  \end{align*}

  The function $Y_m-K_m$ is nonnegative and vanishes outside $B_{2\lambda}$. In $\nu\otimes\nu$ we drop the nonnegative
  $\mu\otimes\mu$ part and bound each of the two mixed parts by $\norm\mu\int_{B_{2\lambda}}Y_m=\norm\mu\,\mathcal V_m(2\lambda)$:
  \begin{equation*}
    \int_{\triangle^c}(Y_m-K_m)\,\dd\nu\otimes\nu\ge\frac1{N^2}\sum_{i\ne j}(Y_m-K_m)(x_i-x_j)-2\norm\mu\,\mathcal V_m(2\lambda).
  \end{equation*}

  We combine the last two displays and integrate against $\varrho_0$. As at the start of the proof of
  Theorem~\ref{thm:kl_commutator}, $\beta_m^\lambda$ and $\widetilde Y_m\le Y_0(\lambda)$ depend continuously on $m$, so
  $K_m(z)$ is continuous in $m$ by dominated convergence. This is justified by Tonelli's theorem, applied to each of
  the four parts of $\nu\otimes\nu$, whose integrals against $g$ are finite. By $0\le\int K_m\varrho_0\le\min\{g,g(\lambda)\}$ and \eqref{eq:dict},
  \begin{equation*}
    2F\ge\frac1{N^2}\sum_{i\ne j}\Big(g-\int K_m\varrho_0\Big)(x_i-x_j)-2\norm\mu\,G(2\lambda)-\frac{g(\lambda)}N .
  \end{equation*}

  As $\omega_d\lambda^dg(\lambda)\le G(\lambda)$ and $N^{-1}=\norm\mu\lambda^d$, we have $g(\lambda)/N\le\norm\mu\,G(\lambda)/\omega_d$.
  Each term of the double sum is nonnegative and at least $g(x_i-x_j)-g(\lambda)$. Keeping for each $i$ only a nearest
  neighbor $j$, for which $g(x_i-x_j)=g(r_i)$, and using the bound on $g(\lambda)/N$,
  \begin{equation*}
    \frac1{N^2}\sum_i\big(g(r_i)-g(\lambda)\big)_+\le2F+2\norm\mu\,G(2\lambda)+\frac{\norm\mu\,G(\lambda)}{\omega_d},
  \end{equation*}
  which is \eqref{eq:coerc} because $G(\lambda)\le G(2\lambda)$. The left side is nonnegative, so
  $F\ge-C\norm\mu\,G(2\lambda)$.

  For \eqref{eq:Gbound} we first bound $\mathcal W$ by $F$ and $\frac1{N^2}\sum_ig(\eta_i)$. We expand $\mathcal E_m[\bar\nu]$ with
  $\bar\nu=\frac1N\sum_i\beta_i-\mu$. For $i\ne j$ the ball $B_i$ does not meet $\partial B_j$ and
  $x_i\notin B_j$, so \eqref{eq:ext} gives
  $\iint Y_m\,\dd\beta_i\,\dd\beta_j=\int Y_m(\cdot-x_i)\,\dd\beta_j=Y_m(x_i-x_j)$. For $i=j$ we use
  \eqref{eq:selfenergy}, and for the mixed terms $Y_m*\beta_i=Y_m(\cdot-x_i)-w_i$. Thus
  \begin{align*}
    \mathcal E_m[\bar\nu]
     & =\Big(\frac1{N^2}\sum_{i\ne j}Y_m(x_i-x_j)-\frac2N\sum_iU(x_i)+\iint Y_m\,\mu\otimes\mu\Big)                         \\
     & \qquad+\frac1{N^2}\sum_iY_m(\eta_i)\,\beta_i(\partial B_i)+\frac2N\sum_i\int_{B_i}w_i\,\mu                           \\
     & \le\int_{\triangle^c}Y_m\,\dd\nu\otimes\nu+\frac1{N^2}\sum_iY_m(\eta_i)+\frac{2\norm\mu}N\sum_i\mathcal V_m(\eta_i).
  \end{align*}

  Integrating against $\varrho_0$ with \eqref{eq:dict} and $G(\eta_i)\le G(\lambda)$,
  \begin{equation}\label{eq:Gup}
    \mathcal W=\int\mathcal E_m[\bar\nu]\,\varrho_0+\frac1{N^2}\sum_ig(\eta_i)\le2F+\frac2{N^2}\sum_ig(\eta_i)+2\norm\mu\,G(\lambda).
  \end{equation}

  Next we bound $\frac1{N^2}\sum_ig(\eta_i)$ in \eqref{eq:Gup}, so that close pairs pay for the swept self-energies.
  Here \eqref{eq:A3} plays the role of the homogeneity of the Riesz kernel. It ensures that shrinking the radius
  by a fixed factor raises the self-energy by at most a fixed factor. We use
  $\omega_d\eta^dg(\eta)\le G(\eta)$. If $r_i\le\lambda$, the sweeping radius $\eta_i=r_i/4$ is a quarter of the distance to
  the nearest neighbor, and \eqref{eq:A3} at $r_i\le1$ compares the swept self-energy with the interaction with that
  neighbor:
  \begin{equation*}
    g(\eta_i)\le\frac{G(r_i/4)}{\omega_d(r_i/4)^d}\le\frac{4^d}{\omega_d}\,\frac{G(r_i)}{r_i^d}\le C_\star\,g(r_i).
  \end{equation*}
  If $r_i>\lambda$, then $\eta_i=\lambda/4$, and the same computation with \eqref{eq:A3} at $\lambda$ gives
  $g(\eta_i)\le C_\star\,g(\lambda)$.

  Summing over $i$ with $g(r_i)\le(g(r_i)-g(\lambda))_++g(\lambda)$, \eqref{eq:coerc}
  and the bound on $g(\lambda)/N$,
  \begin{equation*}
    \frac1{N^2}\sum_ig(\eta_i)\le C_\star\Big(\frac1{N^2}\sum_i\big(g(r_i)-g(\lambda)\big)_++\frac{g(\lambda)}N\Big)
    \le C_\star\big(2F+C\norm\mu\,G(2\lambda)\big).
  \end{equation*}
  Inserting this in \eqref{eq:Gup} gives \eqref{eq:Gbound}.
\end{proof}

\begin{proof}[Proof of Theorem~\ref{thm:main}]
  Insert \eqref{eq:Gbound} into \eqref{eq:kl}. With $C$ the constant of \eqref{eq:kl}
  and $C'$ that of \eqref{eq:Gbound}, this gives \eqref{eq:main} with $C_1=(2+4C_\star)C$ and
  $C_2=\frac{C'(1+C_\star)}{2+4C_\star}$.
\end{proof}

\subsection{The mean-field limit}\label{sec:mfl-limit}

With the commutator and coercivity estimates in hand, the mean-field limit follows the standard modulated-energy
argument. We give the details because the kernel class is general. In particular the force $\nabla g$ need not be
locally integrable.

Let $M$ be a constant $d\times d$ matrix whose symmetric part is positive semidefinite.
The particles move by
\begin{equation}\label{eq:flow}
  \dot x_i=-\frac1NM\sum_{j\ne i}\nabla g(x_i-x_j),\qquad i=1,\dots,N,
\end{equation}
and the expected limit is the solution of
\begin{equation}\label{eq:mfe}
  \partial_t\mu+\operatorname{div}(\mu\,v)=0,\qquad v=-M\nabla(g*\mu).
\end{equation}
For $M=\mathrm{Id}$ the dynamics is a gradient flow, and for antisymmetric $M$ it is conservative.
We write $X_N^t$, $\mu_N^t$, $\mu^t$, $v^t$ and $\lambda_t=(N\norm{\mu^t})^{-1/d}$, and $F_N(t):=F_g(X_N^t,\mu^t)$, with $F_g$ as in \eqref{eq:FN-intro}.

\begin{assumption}\label{ass:mf}
  Let $T>0$ and let $x_1^0,\dots,x_N^0$ be distinct. Let $\mu\in C([0,T];L^1(\R^d))$, with each $\mu^t$ a probability
  density in $C^{1,1}(\R^d)$, solve \eqref{eq:mfe} in $\mathcal D'((0,T)\times\R^d)$, and
  \begin{equation*}
    K_T:=\sup_t\big(\norm{\mu^t}+\norm{\nabla\mu^t}+\norm{\nabla^2\mu^t}\big)<\infty .
  \end{equation*}
  Moreover $\sup_t\norm{\nabla\mu^t}_{L^1}<\infty$, so that $\partial_t\mu^t=-\operatorname{div}(\mu^tv^t)$ lies in
  $L^1\cap L^\infty$. The function $t\mapsto F_N(t)$ is absolutely continuous on $[0,T]$, and for almost every $t$ the time derivative commutes
  with the integrals defining $H=g*\mu^t$ and $\int H\mu^t$, and the chain rule holds for $t\mapsto H(x_i^t,t)$.
\end{assumption}

Proposition~\ref{prop:assok} below derives from Assumption~\ref{ass:mf} a lower bound on $\norm{\mu^t}$, velocity bounds
and the absence of collisions. We write $\Gamma_0:=\int(1+m^2)^{-1}\varrho_0(\dd m)$ and fix $m_0>0$ with
$q_0:=\varrho_0([0,m_0])>0$, which exists because $g>0$ forces $\varrho_0\ne0$.

\begin{lemma}[Kernel bounds]\label{lem:kernel}
  The kernel $g$ is $C^\infty$ on $\R^d\setminus\{0\}$, and for every multi-index $\alpha$, with $C_\alpha=C(d,\alpha)$,
  \begin{equation}\label{eq:farbd}
    \abs{\partial^\alpha g(z)}\le C_\alpha\,\Gamma_0\,\abs z^{2-d-\abs\alpha}\qquad(\abs z\ge1).
  \end{equation}
  Moreover $G(2)\le\max\{8C_0,2\}\,\Gamma_0$, and $g(x)\ge c_1q_0\abs x^{2-d}$ for $0<\abs x\le1/m_0$.
\end{lemma}

\begin{proof}
  By AM--GM,
  $m^2t+\frac{\abs z^2}{16t}\ge\frac{m\abs z}2$. Writing $e^{-\abs z^2/(8t)}=e^{-\abs z^2/(16t)}e^{-\abs z^2/(16t)}$
  in the bound on $\partial^\alpha p_t$ behind \eqref{eq:kernelbd} and inserting it in \eqref{eq:heatrep},
  \begin{equation*}
    \abs{\partial^\alpha Y_m(z)}\le C_\alpha\,e^{-m\abs z/2}\int_0^\infty t^{-\frac{d+\abs\alpha}2}e^{-\frac{\abs z^2}{16t}}\,\dd t
    =C_\alpha'\,e^{-m\abs z/2}\abs z^{2-d-\abs\alpha}.
  \end{equation*}
  The function $x^2e^{-x/2}$ has maximum $16e^{-2}<3$ on $[0,\infty)$, so $(1+m^2)e^{-m/2}\le4$, and for $\abs z\ge1$
  \begin{equation*}
    \abs{\partial^\alpha Y_m(z)}\le4C_\alpha'\,(1+m^2)^{-1}\abs z^{2-d-\abs\alpha}.
  \end{equation*}

  On $\{\abs z\ge a\}$ with $a>0$ the same computation gives a bound $C_{a,\alpha}(1+m^2)^{-1}$, integrable against
  $\varrho_0$. So $g=\int Y_m\varrho_0$ may be differentiated under the integral and is $C^\infty$ away from the origin, and
  \eqref{eq:farbd} follows from the bound on $\partial^\alpha Y_m$ for $\abs z\ge1$.

  By \eqref{eq:Yupper}, $\mathcal V_m(2)\le\min\{4C_0,m^{-2}\}$. This is at
  most $4C_0\le\frac{8C_0}{1+m^2}$ if $m\le1$ and at most $m^{-2}\le\frac2{1+m^2}$ if $m\ge1$, so \eqref{eq:dict} gives
  $G(2)\le\max\{8C_0,2\}\Gamma_0$. For the lower bound, if $m\le m_0$ and $\abs x\le1/m_0$ then $m\abs x\le1$, and \eqref{eq:Ylower}
  gives $g(x)\ge\int_{[0,m_0]}Y_m(x)\,\varrho_0(\dd m)\ge c_1q_0\abs x^{2-d}$.
\end{proof}

\begin{lemma}[The velocity field]\label{lem:vel}
  Let $\mu$ be a probability density with $\norm\mu$, $\norm{\nabla\mu}$ and $\norm{\nabla^2\mu}$ finite, and let
  $v=-M\nabla(g*\mu)$. Then $v\in C^1(\R^d)$, and there is $C_3=C_3(d)$, independent of $M$, $\mu$ and $\varrho_0$, with
  \begin{equation*}
    \norm v_\infty\le\abs M\big(G(2)\norm{\nabla\mu}+C_3\Gamma_0\big),\qquad
    \norm{\nabla v}\le\abs M\big(G(2)\norm{\nabla^2\mu}+C_3\Gamma_0\big).
  \end{equation*}
\end{lemma}

\begin{proof}
  Fix $\chi\in C_c^\infty(B_2)$ with $0\le\chi\le1$ and $\chi=1$ on $B_1$. Then $\chi g\in L^1$ with $\int\chi g\le G(2)$.
  Every derivative of $(1-\chi)g$ of order at most $2$ is supported in $\{\abs z\ge1\}$ and, by \eqref{eq:farbd}, bounded
  by $C_3\Gamma_0$. For $\abs\alpha\le2$,
  \begin{equation*}
    \partial^\alpha(g*\mu)=(\chi g)*\partial^\alpha\mu+\partial^\alpha\big((1-\chi)g\big)*\mu .
  \end{equation*}
  The first term is at most $G(2)\norm{\partial^\alpha\mu}$, and the second is at most $C_3\Gamma_0\int\mu=C_3\Gamma_0$.
  Both are continuous, as convolutions of an integrable and a bounded function, so $v\in C^1$. Since
  $\abs{v}\le\abs M\abs{\nabla(g*\mu)}$ and $\abs{\nabla v}\le\abs M\abs{\nabla^2(g*\mu)}$, with $\abs M$ the operator norm,
  the factor $\abs M$ multiplies both terms of each bound.
\end{proof}

\begin{lemma}[No collisions]\label{lem:nocoll}
  Let $x_1^0,\dots,x_N^0$ be distinct. Then \eqref{eq:flow} has a unique solution $X_N^t$ for all $t\ge0$, of class $C^1$,
  and with $\Sigma_N:=\sum_{i\ne j}g(x_i^0-x_j^0)$,
  \begin{equation*}
    \min_{i\ne j}\abs{x_i^t-x_j^t}\ge r_\star:=\min\Big\{\frac1{m_0},\Big(\frac{2c_1q_0}{\Sigma_N}\Big)^{\frac1{d-2}}\Big\}\qquad(t\ge0).
  \end{equation*}
\end{lemma}

\begin{proof}
  By Lemma~\ref{lem:kernel} the right side of \eqref{eq:flow} is $C^\infty$ on the open set $\mathcal O$ of configurations of
  distinct points, so there is a unique maximal solution on some $[0,T^\star)$. Put
  $e_i:=\frac1N\sum_{j\ne i}\nabla g(x_i-x_j)$, so that $\dot x_i=-Me_i$. As $\nabla g$ is odd,
  \begin{equation*}
    \frac{\dd}{\dd t}\sum_{i\ne j}g(x_i-x_j)=\sum_{i\ne j}\nabla g(x_i-x_j)\cdot(\dot x_i-\dot x_j)
    =2\sum_{i\ne j}\nabla g(x_i-x_j)\cdot\dot x_i=-2N\sum_ie_i\cdot Me_i\le0 .
  \end{equation*}

  Let $t<T^\star$. By the last display $\sum_{i\ne j}g(x_i^t-x_j^t)\le\Sigma_N$. The terms are positive and each pair
  occurs twice, so
  $g(x_i^t-x_j^t)\le \Sigma_N/2$ for $i\ne j$. If
  $\abs{x_i^t-x_j^t}\le1/m_0$, Lemma~\ref{lem:kernel} gives $c_1q_0\abs{x_i^t-x_j^t}^{2-d}\le \Sigma_N/2$, that is
  $\abs{x_i^t-x_j^t}\ge(2c_1q_0/\Sigma_N)^{1/(d-2)}$. The minimal distance therefore stays at least $r_\star$.

  Hence $\abs{\dot x_i}\le\abs M\sup_{\abs z\ge r_\star}\abs{\nabla g}$, which is finite by \eqref{eq:farbd} and the
  continuity of $\nabla g$ on $\{r_\star\le\abs z\le1\}$. Suppose that $T^\star<\infty$. Then the uniform velocity bound
  keeps the particles in a bounded set on $[0,T^\star)$. Together with the
  lower bound $r_\star$ on the pairwise distances, this confines the configuration to a compact subset of $\mathcal O$, so
  the solution can be continued beyond $T^\star$, a contradiction. Hence $T^\star=\infty$.
\end{proof}

\begin{proposition}\label{prop:assok}
  Under Assumption~\ref{ass:mf}:
  \begin{enumerate}
    \item For every $t$, $v^t\in C^1$ and
          \begin{equation*}
            \norm{v^t}_\infty+\norm{\nabla v^t}\le\Lambda_\star:=\abs M\big(G(2)K_T+2C_3\Gamma_0\big).
          \end{equation*}
    \item $a_T:=\inf_t\norm{\mu^t}\ge\norm{\mu^0}\,e^{-dT\Lambda_\star}>0$.
    \item The paths $x_i^t$ are $C^1$ and stay distinct on $[0,T]$.
  \end{enumerate}
\end{proposition}

\begin{proof}
  Item~1 is Lemma~\ref{lem:vel} with $\norm{\nabla\mu^t}+\norm{\nabla^2\mu^t}\le K_T$, and item~3 is
  Lemma~\ref{lem:nocoll}. For item~2, item~1 gives $\int_0^T(\norm{v^t}_\infty+\mathrm{Lip}(v^t))\,\dd t\le T\Lambda_\star$.
  For such velocity fields the continuity equation has a unique narrowly continuous solution with initial datum $\mu^0$,
  namely $\mu^t=(X_t)_\#\mu^0$ with $X_t$ the flow of $v$ \cite[Chapter~8]{AGS08}. As $v^t\in C^1$, the Jacobian of $X_t$ is
  $\exp\int_0^t\operatorname{div}v^\tau(X_\tau)\,\dd\tau$ by Liouville's formula, so
  \begin{equation*}
    \mu^t(X_t(a))=\mu^0(a)\exp\Big(-\int_0^t\operatorname{div}v^\tau(X_\tau(a))\,\dd\tau\Big)\ge\mu^0(a)\,e^{-dT\Lambda_\star},
  \end{equation*}
  using $\abs{\operatorname{div}v}\le d\norm{\nabla v}$. Taking the supremum over $a$ gives item~2.
\end{proof}

\begin{remark}
  Assumption~\ref{ass:mf} asks of the limit only $K_T<\infty$, the bound on $\norm{\nabla\mu^t}_{L^1}$ and the
  time regularity of $F_N$. The commutator estimate
  itself needs only $\mu^t\in L^\infty$. The derivatives of $\mu^t$ enter through the Lipschitz bound on $v^t$
  (Lemma~\ref{lem:vel}) and the principal values in the proof of Theorem~\ref{thm:mfl}. We expect the time regularity of
  $F_N$ to follow from $K_T<\infty$ and \eqref{eq:mfe}, but we do not prove it. Whether $K_T<\infty$ holds depends on the
  kernel. For the Coulomb kernel with $M=\mathrm{Id}$ regular solutions exist for all times, while for the Riesz kernels
  with $d-1<s<d$ and $M=\mathrm{Id}$ even the local-in-time propagation of regularity was open at the time of
  \cite{Ser20}. See \cite[Section~1.3]{Ser20} for both statements and for references. We do not address this question,
  and Theorem~\ref{thm:mfl} is conditional on this regularity.
\end{remark}

For $N\ge1/a_T$ we have $\lambda_t\le(Na_T)^{-1/d}\le1$ for every $t$, and we set
\begin{equation}\label{eq:epsN}
  \varepsilon_N:=K_T\,G\big(2(Na_T)^{-1/d}\big)\ \ge\ \sup_t\norm{\mu^t}\,G(2\lambda_t).
\end{equation}
Since $G(\eta)\to0$ as $\eta\to0$, $\varepsilon_N\to0$ as $N\to\infty$. This is the purpose of the lower bound
$a_T=\inf_{t\le T}\norm{\mu^t}>0$: it makes the reference spacing $\lambda_t$ tend to $0$ uniformly in $t\in[0,T]$ as
$N\to\infty$, so that the time-dependent error terms are all bounded by the single quantity $\varepsilon_N$.

\begin{theorem}\label{thm:mfl}
  Under Assumption~\ref{ass:mf} and $N\ge1/a_T$, with $a_T$ as in Proposition~\ref{prop:assok}, there is $C=C(d,c_\star)$ such that
  \begin{equation}\label{eq:mfl}
    \sup_{0\le t\le T}\abs{F_N(t)}\le\big(\abs{F_N(0)}+C\varepsilon_N\big)\exp\Big(C\int_0^T\norm{\nabla v^t}\,\dd t\Big)+C\varepsilon_N .
  \end{equation}
  Moreover, with $m_0$ and $q_0$ as before Lemma~\ref{lem:kernel}, for every $\varphi\in C_c^\infty(\R^d)$ and $t\in[0,T]$,
  \begin{equation}\label{eq:weak}
    q_0\Big|\int\varphi\,\dd(\mu_N^t-\mu^t)\Big|\le\big(\norm{\Delta\varphi}_\infty+m_0^2\norm\varphi_\infty\big)\frac{\varepsilon_N}{K_T}
    +C\big(\norm{\nabla\varphi}_{L^2}+m_0\norm\varphi_{L^2}\big)\big(q_0(\abs{F_N(t)}+\varepsilon_N)\big)^{1/2}.
  \end{equation}
  In particular, if $F_N(0)\to0$ then $\sup_{t\le T}\abs{F_N(t)}\to0$, and $\mu_N^t\rightharpoonup\mu^t$ for every $t\in[0,T]$.
\end{theorem}

The proof follows the modulated-energy method. Since $\nabla g$ need not be locally integrable, the time derivative of
$F_N$ is computed with principal values.
\begin{enumerate}[\itshape Step 1.]
  \item For bounded, Lipschitz and integrable $\varphi$,
        \begin{equation*}
          \mathrm{p.v.}\!\int\nabla g(x-y)\,\varphi(y)\,\dd y=\nabla(g*\varphi)(x),
        \end{equation*}
        and the truncated integrals are bounded uniformly in $x$ and $\delta\le1$. This gives a
        meaning to the integrals of $\nabla g$ against $\mu$ and $\mu v$ in $\frac{\dd F_N}{\dd t}$, and the uniform bound
        gives the domination for $\delta\to0$ in Step~2.
  \item By Step~1, the derivative of $F_N$ is expressed through the velocities $\dot x_i$ of the particles, the
        velocity $v$ of the background, and the field $E_i$ of $\nu$ at $x_i$ without self-interaction.
  \item Splitting $\dot x_i=v(x_i)+(\dot x_i-v(x_i))$, the part with $v$ is a transport derivative, and symmetrizing it
        gives $\frac12I_g(v,X_N,\mu)$. The rest is $\frac1N\sum_i(\dot x_i-v(x_i))\cdot E_i$. Since $\dot x_i-v(x_i)=-ME_i$
        and $M+M^{\mathsf T}\ge0$, this correction is nonpositive. Hence $\frac{\dd F_N}{\dd t}\le\frac12\abs{I_g}$.
  \item Theorem~\ref{thm:kl_commutator} and Lemma~\ref{lem:coerc} bound $\abs{I_g}$ by
        $C\norm{\nabla v^t}(F_N+C\varepsilon_N)$. As $F_N\ge-C_F\varepsilon_N$, Gronwall's lemma for $\Psi:=F_N+C_F\varepsilon_N\ge0$
        gives \eqref{eq:mfl}.
  \item Step~4 propagates smallness of the corrected modulated energy. It remains to show that this implies weak
        convergence of the empirical measures. We test $\nu$ against $\varphi\in C_c^\infty(\R^d)$. The mean-value identity compares $\nu$
        with $\bar\nu$ at a cost $\frac1N\sum_i\mathcal V_m(\eta_i)$, the energy controls $\bar\nu$, and
        integrating over $m\in[0,m_0]$ gives a bound that tends to $0$ by Lemma~\ref{lem:coerc} and \eqref{eq:mfl}.
\end{enumerate}

\begin{proof}
  Fix $t$ and drop it from the notation. Write $\nu=\mu_N-\mu$ and
  $H=g*\mu$, so $v=-M\nabla H$. In Step~1, $\varphi\in L^1(\R^d)$ is bounded and Lipschitz.

  \emph{Step 1.} Principal values are needed: for the Riesz kernels of Example~\ref{ex:kernels}, $\abs{\nabla g(x)}=\abs x^{-s-1}$, which is not integrable near $0$ when $s\ge d-1$.
  Since $\int_{B_1}g=G(1)$ and $g\le g(1)$ outside $B_1$, the convolution $g*\varphi$ is defined. By Step~1 of
  the proof of Theorem~\ref{thm:kl_commutator}, $\abs{\nabla g}\le C_{\varrho_0}$ on $\{\abs z\ge1\}$. With $n=z/\abs z$, the
  distributional gradient of $g\mathbf 1_{\{\abs z\ge1\}}$ is $\nabla g\,\mathbf 1_{\{\abs z>1\}}+g(1)\,n\,\dd S_{\{\abs z=1\}}$, so
  \begin{multline*}
    \nabla(g*\varphi)(x)=\int_{\abs z<1}g(z)\,\nabla\varphi(x-z)\,\dd z\\
    +g(1)\int_{\abs z=1}\varphi(x-z)\,n\,\dd S+\int_{\abs z\ge1}\nabla g(z)\,\varphi(x-z)\,\dd z .
  \end{multline*}

  Let $0<\delta<1$. The outer normal of $\{\delta<\abs z<1\}$ is $n$ on $\abs z=1$ and $-n$ on $\abs z=\delta$, so
  integrating by parts,
  \begin{multline*}
    \int_{\delta<\abs z<1}\nabla g(z)\,\varphi(x-z)\,\dd z=\int_{\delta<\abs z<1}g(z)\,\nabla\varphi(x-z)\,\dd z\\
    +g(1)\int_{\abs z=1}\varphi(x-z)\,n\,\dd S-g(\delta)\int_{\abs z=\delta}\varphi(x-z)\,n\,\dd S .
  \end{multline*}
  Adding $\int_{\abs z\ge1}\nabla g(z)\,\varphi(x-z)\,\dd z$ to both sides and subtracting the first formula of this step gives
  \begin{multline*}
    \int_{\abs z>\delta}\nabla g(z)\,\varphi(x-z)\,\dd z-\nabla(g*\varphi)(x)\\
    =-\int_{\abs z<\delta}g(z)\,\nabla\varphi(x-z)\,\dd z-g(\delta)\int_{\abs z=\delta}\varphi(x-z)\,n\,\dd S .
  \end{multline*}
  The first term is at most $\norm{\nabla\varphi}G(\delta)$. As $\int_{\abs z=\delta}n\,\dd S=0$, the second equals
  $-g(\delta)\int_{\abs z=\delta}(\varphi(x-z)-\varphi(x))\,n\,\dd S$, which is at most
  $g(\delta)\norm{\nabla\varphi}\,\delta\cdot d\,\omega_d\delta^{d-1}\le d\norm{\nabla\varphi}G(\delta)$, since
  $\omega_d\delta^dg(\delta)\le G(\delta)$. Both tend to $0$ with $\delta$. Hence
  \begin{equation}\label{eq:pv}
    \mathrm{p.v.}\!\int\nabla g(x-y)\,\varphi(y)\,\dd y:=\lim_{\delta\to0}\int_{\abs{x-y}>\delta}\nabla g(x-y)\,\varphi(y)\,\dd y
    =\nabla(g*\varphi)(x).
  \end{equation}

  Inserting $\abs{\nabla g}\le C_{\varrho_0}$ on $\{\abs z\ge1\}$ and $\abs{\partial B_1}=d\,\omega_d$ in the first formula of
  this step gives
  \begin{equation*}
    \abs{\nabla(g*\varphi)(x)}\le\norm{\nabla\varphi}\,G(1)+d\,\omega_d\,g(1)\norm\varphi_\infty+C_{\varrho_0}\norm\varphi_{L^1}.
  \end{equation*}
  The argument above, which also applies for $\delta=1$ (empty annulus), shows that the truncated integral differs from $\nabla(g*\varphi)(x)$ by at most $(d+1)\norm{\nabla\varphi}\,G(\delta)\le(d+1)\norm{\nabla\varphi}\,G(1)$.
  Hence, uniformly in $x$ and $\delta\le1$,
  \begin{multline}\label{eq:pvbound}
    \Big|\int_{\abs{x-y}>\delta}\nabla g(x-y)\,\varphi(y)\,\dd y\Big|\\
    \le(d+2)\norm{\nabla\varphi}\,G(1)+d\,\omega_d\,g(1)\norm\varphi_\infty+C_{\varrho_0}\norm\varphi_{L^1}.
  \end{multline}
  We apply \eqref{eq:pv} and \eqref{eq:pvbound} with $\varphi=\mu$ and $\varphi=\mu v_k$, which are integrable, bounded and
  Lipschitz by Assumption~\ref{ass:mf} and Proposition~\ref{prop:assok}. Below, every integral of $\nabla g$ against $\mu$ is such a principal value, and
  $D_\delta:=\{\abs{x-y}>\delta\}$.

  \emph{Step 2.} Expanding \eqref{eq:FN-intro},
  \begin{equation*}
    F_N=\frac1{2N^2}\sum_{i\ne j}g(x_i-x_j)-\frac1N\sum_iH(x_i)+\frac12\int H\,\mu .
  \end{equation*}
  Since $g$ is even and $\nabla g$ odd,
  \begin{equation*}
    \frac{\dd}{\dd t}\,\frac1{2N^2}\sum_{i\ne j}g(x_i-x_j)=\frac1{N^2}\sum_{i\ne j}\nabla g(x_i-x_j)\cdot\dot x_i .
  \end{equation*}
  By \eqref{eq:mfe} and \eqref{eq:pv} with $\varphi=\mu v_k$,
  \begin{equation*}
    \partial_tH=g*\partial_t\mu=-\sum_k\partial_k\big(g*(\mu v_k)\big)=-\,\mathrm{p.v.}\!\int\nabla g(\cdot-y)\cdot v(y)\,\mu(y)\,\dd y,
  \end{equation*}
  so
  \begin{equation*}
    \frac{\dd}{\dd t}\Big(-\frac1N\sum_iH(x_i)\Big)=-\frac1N\sum_i\nabla H(x_i)\cdot\dot x_i+\frac1N\sum_i\int\nabla g(x_i-y)\cdot v(y)\,\mu(y)\,\dd y,
  \end{equation*}
  and $\frac{\dd}{\dd t}\frac12\int H\mu=\int H\,\partial_t\mu=\int\nabla H\cdot v\,\mu$.

  Let $E_i$ be the field of $\nu$ at $x_i$ without self-interaction. By \eqref{eq:pv} with $\varphi=\mu$, for
  $\delta<\min_{i\ne j}\abs{x_i-x_j}$,
  \begin{equation*}
    E_i:=\lim_{\delta\to0}\int_{\abs{x_i-y}>\delta}\nabla g(x_i-y)\,\dd\nu(y)=\frac1N\sum_{j\ne i}\nabla g(x_i-x_j)-\nabla H(x_i).
  \end{equation*}
  Adding the three derivatives above, the terms with $\dot x_i$ combine to $\frac1N\sum_i\dot x_i\cdot E_i$, so
  \begin{equation}\label{eq:dFN-raw}
    \frac{\dd F_N}{\dd t}=\frac1N\sum_i\dot x_i\cdot E_i+\frac1N\sum_i\int\nabla g(x_i-y)\cdot v(y)\,\mu(y)\,\dd y+\int\nabla H\cdot v\,\mu .
  \end{equation}

  \emph{Step 3.} Write $\dot x_i=v(x_i)+(\dot x_i-v(x_i))$ in \eqref{eq:dFN-raw}. The terms with $v$ are a principal value
  of a double integral against $\nu$. Indeed, $\nabla g$ is bounded on $D_\delta$, and for $\delta<\min_{i\ne j}\abs{x_i-x_j}$
  \begin{align*}
    \int_{D_\delta}\nabla g(x-y)\cdot v(x)\,\dd\nu(x)\,\dd\nu(y)
     & =\frac1{N^2}\sum_{i\ne j}\nabla g(x_i-x_j)\cdot v(x_i)                                 \\
     & \qquad-\frac1N\sum_iv(x_i)\cdot\int_{\abs{x_i-y}>\delta}\nabla g(x_i-y)\,\mu(y)\,\dd y \\
     & \qquad-\frac1N\sum_j\int_{\abs{x-x_j}>\delta}\nabla g(x-x_j)\cdot v(x)\,\mu(x)\,\dd x  \\
     & \qquad+\iint_{D_\delta}\nabla g(x-y)\cdot v(x)\,\mu(x)\mu(y)\,\dd x\,\dd y .
  \end{align*}
  As $\delta\to0$, the first two terms tend to $\frac1N\sum_iv(x_i)\cdot E_i$. Since $\nabla g$ is odd, the third tends
  to the middle term of \eqref{eq:dFN-raw}. The fourth equals
  \begin{equation*}
    \int v(x)\mu(x)\cdot\int_{\abs{x-y}>\delta}\nabla g(x-y)\mu(y)\,\dd y\,\dd x
  \end{equation*}
  and tends to $\int\nabla H\cdot v\,\mu$ by \eqref{eq:pv} and dominated convergence. Indeed, by \eqref{eq:pvbound} with
  $\varphi=\mu$ the inner integral is bounded by a constant $C_\mu$, uniformly in $x$ and $\delta\le1$, so the integrand in
  $x$ is dominated by $C_\mu\abs{v(x)}\mu(x)\le C_\mu\norm v_\infty\,\mu(x)$, which is integrable because $\int\mu=1$.
  Therefore
  \begin{equation*}
    \frac{\dd F_N}{\dd t}=\lim_{\delta\to0}\int_{D_\delta}\nabla g(x-y)\cdot v(x)\,\dd\nu(x)\,\dd\nu(y)+\frac1N\sum_i\big(\dot x_i-v(x_i)\big)\cdot E_i .
  \end{equation*}

  At fixed $\delta$ the first integral on the right converges absolutely and $D_\delta$ is symmetric. Exchanging $x$ and $y$ in half of it
  and using that $\nabla g$ is odd,
  \begin{equation*}
    \int_{D_\delta}\nabla g(x-y)\cdot v(x)\,\dd\nu^{\otimes2}=\frac12\int_{D_\delta}\big(v(x)-v(y)\big)\cdot\nabla g(x-y)\,\dd\nu^{\otimes2}.
  \end{equation*}
  The integrand on the right is at most $\norm{\nabla v}\abs{x-y}\abs{\nabla g(x-y)}$ for $\abs{x-y}<1$ and $2\norm v_\infty\abs{\nabla g(x-y)}$
  otherwise, which is integrable against $(\mu_N+\mu)^{\otimes2}$ on $\triangle^c$ by Steps~1 and~2 of the proof of
  Theorem~\ref{thm:kl_commutator}. By dominated convergence the limit is $\frac12I_g(v,X_N,\mu)$.

  For the error term, \eqref{eq:flow} and
  $v=-M\nabla H$ give $\dot x_i-v(x_i)=-ME_i$, so $\big(\dot x_i-v(x_i)\big)\cdot E_i=-E_i\cdot ME_i$. Moreover
  $E_i\cdot ME_i=E_i\cdot\frac12(M+M^{\mathsf T})E_i\ge0$. Hence
  \begin{equation}\label{eq:dFN}
    \frac{\dd F_N}{\dd t}=\frac12I_g(v,X_N,\mu)-\frac1N\sum_iE_i\cdot ME_i\le\frac12\,\abs{I_g(v,X_N,\mu)} .
  \end{equation}
  The derivative thus splits into a transport commutator and a nonpositive correction, which measures the mismatch
  $\dot x_i-v(x_i)=-ME_i$ between the particle velocities and the continuum velocity at the particles. The sign of the
  correction comes from positivity of the symmetric part of $M$. When $M$ is antisymmetric, the correction vanishes.

  \emph{Step 4.} By Lemma~\ref{lem:coerc} and
  \eqref{eq:epsN}, $F_N\ge-C_F\varepsilon_N$ for a constant $C_F$, and
  $\mathcal W\le(2+4C_\star)F_N+C\varepsilon_N$. By Theorem~\ref{thm:kl_commutator} with $v=v^t$, $\mu=\mu^t$ and $\lambda_t\le1$, as in the proof of
  Theorem~\ref{thm:main},
  \begin{equation*}
    \abs{I_g(v^t,X_N^t,\mu^t)}\le C\norm{\nabla v^t}\,\mathcal W\le C\norm{\nabla v^t}\big((2+4C_\star)F_N+C\varepsilon_N\big).
  \end{equation*}

  Let $\Psi(t):=F_N(t)+C_F\varepsilon_N\ge0$. Then $(2+4C_\star)F_N+C\varepsilon_N\le(2+4C_\star)\Psi+C\varepsilon_N$, and
  \eqref{eq:dFN} with the last display gives, for almost every $t$,
  \begin{equation*}
    \frac{\dd}{\dd t}\big(\Psi+\varepsilon_N\big)=\frac{\dd F_N}{\dd t}\le C\norm{\nabla v^t}\big(\Psi+\varepsilon_N\big).
  \end{equation*}
  By Gronwall, $\Psi(t)+\varepsilon_N\le(\Psi(0)+\varepsilon_N)\exp(C\int_0^t\norm{\nabla v^\tau}\,\dd\tau)$. Since
  $\Psi(0)\le\abs{F_N(0)}+C_F\varepsilon_N$ and $F_N=\Psi-C_F\varepsilon_N$,
  \begin{equation*}
    F_N(t)\le\Psi(t)+\varepsilon_N\le\big(\abs{F_N(0)}+(C_F+1)\varepsilon_N\big)\exp\Big(C\int_0^T\norm{\nabla v^\tau}\,\dd\tau\Big),
    \qquad -F_N(t)\le C_F\varepsilon_N .
  \end{equation*}
  The two bounds give \eqref{eq:mfl}.

  \emph{Step 5.} Step~4 propagates smallness of the corrected modulated energy. We now show that this control implies
  weak convergence of the empirical measures, by comparing the original fluctuation $\nu$ with its swept version
  $\bar\nu$ and estimating their action on smooth compactly supported test functions.

  Fix $\varphi\in C_c^\infty(\R^d)$ and $m\le m_0$, with $m_0$ and $q_0=\varrho_0([0,m_0])>0$ as before
  Lemma~\ref{lem:kernel}, and $B_i$, $w_i$ as in the proof of Theorem~\ref{thm:yukawa_commutator}. By the mean-value
  identity \eqref{eq:mv} at each $x_i$,
  \begin{equation*}
    \int\varphi\,\dd\nu-\int\varphi\,\dd\bar\nu=\frac1N\sum_i\Big(\varphi(x_i)-\int_{\partial B_i}\varphi\,\dd\beta_i\Big)
    =\frac1N\sum_i\int_{B_i}w_i\,L_m\varphi .
  \end{equation*}
  Since $0\le w_i\le Y_m(\cdot-x_i)$ and $\abs{L_m\varphi}\le\norm{\Delta\varphi}_\infty+m_0^2\norm\varphi_\infty$, this gives
  \begin{equation*}
    \Big|\int\varphi\,\dd\nu-\int\varphi\,\dd\bar\nu\Big|\le\big(\norm{\Delta\varphi}_\infty+m_0^2\norm\varphi_\infty\big)\frac1N\sum_i\mathcal V_m(\eta_i).
  \end{equation*}

  Since $L_m\bar u=\bar\nu$, an integration by parts and Cauchy--Schwarz with \eqref{eq:energyid} give
  \begin{equation*}
    \Big|\int\varphi\,\dd\bar\nu\Big|=\Big|\int\big(\nabla\varphi\cdot\nabla \bar u+m^2\varphi\,\bar u\big)\Big|
    \le\big(\norm{\nabla\varphi}_{L^2}+m_0\norm\varphi_{L^2}\big)\,\mathcal E_m[\bar\nu]^{1/2}.
  \end{equation*}

  Integrating the two bounds over $m\in[0,m_0]$ against $\varrho_0$, with \eqref{eq:dict} and Cauchy--Schwarz in $m$,
  \begin{equation*}
    q_0\,\Big|\int\varphi\,\dd\nu\Big|\le\big(\norm{\Delta\varphi}_\infty+m_0^2\norm\varphi_\infty\big)G(\lambda)
    +\big(\norm{\nabla\varphi}_{L^2}+m_0\norm\varphi_{L^2}\big)q_0^{1/2}\,\mathcal W^{1/2}.
  \end{equation*}
  By Lemma~\ref{lem:coerc}, $\mathcal W\le C(\abs{F_N}+\varepsilon_N)$, and $G(\lambda)\le\varepsilon_N/K_T$, which gives
  \eqref{eq:weak}. If $F_N(0)\to0$, the right side of \eqref{eq:weak} tends to $0$ by \eqref{eq:mfl}, so $\int\varphi\,\dd\mu_N^t\to\int\varphi\,\dd\mu^t$. For
  probability measures, convergence against $C_c^\infty$ functions gives $\mu_N^t\rightharpoonup\mu^t$.
\end{proof}

\section*{Acknowledgements}
The authors are especially grateful for Sylvia Serfaty for introducing the problem of first order commutators to them.

\section*{Use of AI tools}
During the preparation of this article, Claude (Anthropic), an AI assistant, was used to help draft and edit the text,
to restructure and write out proofs, to check computations symbolically and numerically, and to check bibliographic data
and citations against the sources. The authors reviewed and edited all of this material and take full responsibility for
the content of the article.

\appendix
\section{Computations for the examples}\label{app:examples}

These are the computations behind Example~\ref{ex:kernels}, with the notation and bounds of Section~\ref{sec:prelim}.

\subsection{Coulomb and Riesz kernels}\label{app:riesz}
Let $d\ge3$ and $g=\frac1s\abs x^{-s}$ with $s\in[d-2,d)$, the kernels of Theorem~\ref{thm:RS} in dimension $d\ge3$. We
check the two conditions of Definition~\ref{def:adm} and compute the error term of \eqref{eq:main}.

The Riesz kernel is the Green function of $(-\Delta)^{(d-s)/2}$ up to a constant, and $u\mapsto u^{(d-s)/2}$ is a
complete Bernstein function for $s\in(d-2,d)$ \cite[Section~16.2]{SSV}. So for $d-2<s<d$ the kernel has a
K\"all\'en--Lehmann representation by \cite[Theorem~7.3]{SSV}. We compute its measure with \eqref{eq:heatrep}. For $t>0$ the substitution $\tau=m^2t$ gives
\begin{equation*}
  \int_0^\infty e^{-m^2t}\,m^{s-d+1}\,\dd m=\frac12\,t^{-\frac{s-d+2}2}\int_0^\infty e^{-\tau}\,\tau^{\frac{s-d}2}\,\dd\tau
  =\frac12\,\Gamma\Big(\frac{s-d+2}2\Big)\,t^{-\frac{s-d+2}2},
\end{equation*}
which is finite because $s>d-2$. The substitution $w=\abs x^2/(4t)$ gives
\begin{equation*}
  \int_0^\infty(4\pi t)^{-d/2}\,t^{-\frac{s-d+2}2}\,e^{-\frac{\abs x^2}{4t}}\,\dd t
    =(4\pi)^{-d/2}\Big(\frac{\abs x^2}4\Big)^{-s/2}\int_0^\infty w^{\frac s2-1}e^{-w}\,\dd w
    =(4\pi)^{-d/2}\,2^s\,\Gamma\Big(\frac s2\Big)\abs x^{-s}.
\end{equation*}
By Tonelli's theorem the two displays combine to
\begin{equation*}
  \int_0^\infty Y_m(x)\,m^{s-d+1}\,\dd m=\frac12\,\Gamma\Big(\frac{s-d+2}2\Big)\Gamma\Big(\frac s2\Big)\,2^s(4\pi)^{-d/2}\abs x^{-s}.
\end{equation*}
Hence
\begin{equation*}
  g=\int_0^\infty Y_m\,\varrho_0(\dd m),\qquad \varrho_0(\dd m)=c_{d,s}\,m^{s-d+1}\,\dd m,\qquad
  c_{d,s}:=\frac{2^{d+1-s}\,\pi^{d/2}}{s\,\Gamma(\frac s2)\,\Gamma(\frac{s-d+2}2)}>0 .
\end{equation*}
The integrability condition holds, because $(1+m^2)^{-1}m^{s-d+1}\le m^{s-d+1}$ is integrable near $m=0$ when $s-d+1>-1$,
and $(1+m^2)^{-1}m^{s-d+1}\le m^{s-d-1}$ is integrable near $m=\infty$ when $s-d-1<-1$.

For the Coulomb kernel $s=d-2$, the formula for $Y_0$ in Section~\ref{sec:prelim} gives $Y_0(x)=c_d\abs x^{2-d}$ with
$c_d=\frac{\Gamma(d/2-1)}{4\pi^{d/2}}$. Since $(\frac d2-1)\Gamma(\frac d2-1)=\Gamma(\frac d2)$ and
$d\,\omega_d=\frac{2\pi^{d/2}}{\Gamma(d/2)}$,
\begin{equation*}
  (d-2)\,c_d=\frac{2(\frac d2-1)\Gamma(\frac d2-1)}{4\pi^{d/2}}=\frac{\Gamma(\frac d2)}{2\pi^{d/2}}=\frac1{d\,\omega_d}.
\end{equation*}
So $g=\frac1{d-2}\abs x^{2-d}=d\,\omega_d\,Y_0$, that is $\varrho_0=d\,\omega_d\,\delta_0$, and
$\int(1+m^2)^{-1}\varrho_0(\dd m)=d\,\omega_d$.

For the reverse density bound with $s\in[d-2,d)$, polar coordinates give
\begin{equation*}
  G(\eta)=\frac{d\,\omega_d}s\int_0^\eta r^{d-1-s}\,\dd r=\frac{d\,\omega_d}{s(d-s)}\,\eta^{d-s},\qquad\text{so}\qquad
  \frac{\eta^d\,g(\eta)}{G(\eta)}=\frac{\eta^{d-s}/s}{d\,\omega_d\,\eta^{d-s}/(s(d-s))}=\frac{d-s}{d\,\omega_d}.
\end{equation*}
Thus \eqref{eq:A3} holds with equality for every $\eta>0$, with $c_\star=\frac{d-s}{d\,\omega_d}$, so $g$ is a
regular K\"all\'en--Lehmann kernel and the constant of Theorem~\ref{thm:main} depends only on $d$ and $s$.

Since $\norm\mu\lambda^d=\frac1N$,
\begin{equation*}
  \norm\mu\,G(2\lambda)=\norm\mu\,\frac{d\,\omega_d}{s(d-s)}\,2^{d-s}\lambda^{d-s}=\frac{2^{d-s}\,d\,\omega_d}{s(d-s)}\cdot\frac{\lambda^{-s}}N,
\end{equation*}
and \eqref{eq:main} becomes
\begin{equation*}
  \abs{I_g(v,X_N,\mu)}\le C_1\norm{\nabla v}\Big(F_g(X_N,\mu)+C_2\,\frac{\lambda^{-s}}N\Big),
  \qquad C_1,C_2\text{ depending on }d,s.
\end{equation*}
This is the order $\frac1N\lambda^{-s}$ of \eqref{eq:RS}, as claimed in Remark~\ref{rem:RS}, and $\lambda\le1$ is
slightly weaker than $\lambda<1$.

\subsection{Relativistic kernels}\label{app:rel}
Let $d\ge3$, $\sigma\in(0,1)$ and $\widehat g(\xi)=\sigma\big((1+\abs\xi^2)^\sigma-1\big)^{-1}$, the Green function of
$\frac1\sigma\big((1-\Delta)^\sigma-1\big)$. Since $(1+u)^\sigma-1=\sigma u+O(u^2)$ as $u\to0$
and $(1+u)^\sigma-1\sim u^\sigma$ as $u\to\infty$, the symbol behaves like $\abs\xi^{-2}$ at small frequencies and like
$\sigma\abs\xi^{-2\sigma}$ at large ones.

The function $u\mapsto\frac1\sigma\big((1+u)^\sigma-1\big)$ is a complete Bernstein function
\cite[Section~16.2]{SSV}, so $u\mapsto\widehat g$ is a Stieltjes function by \cite[Theorem~7.3]{SSV}, and $g$ has a
K\"all\'en--Lehmann representation. We compute its measure by the Stieltjes inversion formula (see \cite[Chapter~6]{SSV}),
with the contour argument of Appendix~\ref{app:loglap}. Let
$f(z)=\sigma\big((1+z)^\sigma-1\big)^{-1}$ with the principal branch of $(1+z)^\sigma$. It is holomorphic on
$\mathbb C\setminus(-\infty,-1]$ except where $(1+z)^\sigma=1$. As $\abs{\arg(1+z)^\sigma}<\sigma\pi<\pi$, this happens only
for $1+z=1$, so the only singularity off the cut is a simple pole at $z=0$, with residue $1$ since
$(1+z)^\sigma-1=\sigma z+O(z^2)$. For $t>1$ write $A:=(t-1)^\sigma$. The boundary values of $(1+z)^\sigma$ at $z=-t\pm i0$
are $Ae^{\pm i\pi\sigma}$, so
\begin{equation*}
  f(-t+i0)-f(-t-i0)=\sigma\,\frac{Ae^{-i\pi\sigma}-Ae^{i\pi\sigma}}{\abs{Ae^{i\pi\sigma}-1}^2}
  =\frac{-2i\sigma A\sin(\pi\sigma)}{A^2-2A\cos(\pi\sigma)+1}.
\end{equation*}
On $\abs z=R$ we have $\abs{(1+z)^\sigma-1}\ge(R-1)^\sigma-1$, so the large circle contributes at most
\begin{equation*}
  \frac{R\,\sigma}{(R-u)\big((R-1)^\sigma-1\big)}\longrightarrow0\qquad(R\to\infty).
\end{equation*}
Near $z=-1$ the function $f$ stays bounded. The contour argument of Appendix~\ref{app:loglap} with this jump gives, for
$u>0$,
\begin{equation*}
  \frac{\sigma}{(1+u)^\sigma-1}=\frac1u+\int_1^\infty\frac{\rho_\sigma(t)\,\dd t}{u+t},\qquad
  \rho_\sigma(t):=\frac{\sigma\sin(\pi\sigma)}\pi\cdot\frac{(t-1)^\sigma}{(t-1)^{2\sigma}-2(t-1)^\sigma\cos(\pi\sigma)+1}.
\end{equation*}
With $u=\abs\xi^2$ and $t=m^2$ this is \eqref{eq:super} with
\begin{equation*}
  \varrho_0(\dd m)=\delta_0+h_\sigma(m)\,\mathbf 1_{\{m>1\}}\,\dd m,\qquad h_\sigma(m):=2m\,\rho_\sigma(m^2).
\end{equation*}
The same identity at $u=1$ gives $\int(1+m^2)^{-1}\varrho_0(\dd m)=\frac{\sigma}{2^\sigma-1}<\infty$, which is the
integrability condition. Since each $Y_m$ is positive, so is $g$.

Next we bound $h_\sigma$. With $A=(m^2-1)^\sigma$, the denominator of $\rho_\sigma(m^2)$ is
$A^2-2A\cos(\pi\sigma)+1=(A-\cos(\pi\sigma))^2+\sin^2(\pi\sigma)$. Let $m_\sigma:=(1+2^{1/\sigma})^{1/2}$, so that $A\ge2$
exactly when $m\ge m_\sigma$. If $A\ge2$, then $A-\cos(\pi\sigma)\ge A-1\ge\frac A2$ and
$(A-\cos(\pi\sigma))^2+\sin^2(\pi\sigma)\le(A+1)^2\le4A^2$, so
\begin{equation*}
  \frac{\sigma\sin(\pi\sigma)}{4\pi}\,A^{-1}\le\rho_\sigma(m^2)\le\frac{4\sigma\sin(\pi\sigma)}\pi\,A^{-1}.
\end{equation*}
For $m\ge m_\sigma$ we have $m^2\ge3$, hence $\frac{m^2}2\le m^2-1\le m^2$ and $m^{-2\sigma}\le A^{-1}\le2m^{-2\sigma}$. With
$a_\sigma:=\frac{\sigma\sin(\pi\sigma)}{2\pi}$ this gives
\begin{equation*}
  a_\sigma\,m^{1-2\sigma}\le h_\sigma(m)\le32\,a_\sigma\,m^{1-2\sigma}\qquad(m\ge m_\sigma).
\end{equation*}
For $1<m<m_\sigma$ we have $A<2$ and the denominator is at least $\sin^2(\pi\sigma)$, so
$h_\sigma(m)\le2m_\sigma\cdot\frac{2\sigma}{\pi\sin(\pi\sigma)}=:B_\sigma$.

Now let $\eta\le\frac1{2m_\sigma}<1$. By \eqref{eq:Ylower} and \eqref{eq:Yupper}, $Y_m(\eta)\ge c_1\eta^{2-d}$ when
$m\eta\le1$, and $\mathcal V_m(\eta)\le\min\{C_0\eta^2,m^{-2}\}$. For the lower bound on $g$ keep only the masses $m_\sigma\le m\le1/\eta$. Since $m_\sigma\le\frac1{2\eta}$ and $2-2\sigma>0$,
we have $m_\sigma^{2-2\sigma}\le2^{2\sigma-2}\eta^{2\sigma-2}$, so
\begin{equation*}
  g(\eta)\ge c_1\eta^{2-d}a_\sigma\int_{m_\sigma}^{1/\eta}m^{1-2\sigma}\,\dd m
  =c_1\eta^{2-d}a_\sigma\,\frac{\eta^{2\sigma-2}-m_\sigma^{2-2\sigma}}{2-2\sigma}
  \ge c_1a_\sigma k_\sigma\,\eta^{2\sigma-d},
\end{equation*}
where $k_\sigma:=\frac{1-2^{2\sigma-2}}{2-2\sigma}>0$.
For the upper bound on $G$, Tonelli gives $G(\eta)=\int\mathcal V_m(\eta)\,\varrho_0(\dd m)$. We split the masses into
$\{0\}$, $(1,m_\sigma)$, $[m_\sigma,1/\eta]$ and $(1/\eta,\infty)$. On the first three we use $\mathcal V_m(\eta)\le C_0\eta^2$
and on the last $\mathcal V_m(\eta)\le m^{-2}$. With the bounds on $h_\sigma$,
\begin{equation*}
  G(\eta)\le C_0\eta^2+C_0\eta^2B_\sigma m_\sigma+C_0\eta^2\cdot32a_\sigma\frac{\eta^{2\sigma-2}}{2-2\sigma}
  +32a_\sigma\int_{1/\eta}^\infty m^{-1-2\sigma}\,\dd m .
\end{equation*}
The last integral is $\frac{\eta^{2\sigma}}{2\sigma}$, and $\eta^2\le\eta^{2\sigma}$ because $\eta<1$, so
\begin{equation*}
  G(\eta)\le C_\sigma'\,\eta^{2\sigma},\qquad
  C_\sigma':=C_0\big(1+B_\sigma m_\sigma\big)+32a_\sigma\Big(\frac{C_0}{2-2\sigma}+\frac1{2\sigma}\Big).
\end{equation*}
Dividing the two bounds,
\begin{equation*}
  \frac{\eta^d\,g(\eta)}{G(\eta)}\ge c_\sigma:=\frac{c_1a_\sigma k_\sigma}{C_\sigma'}\qquad\text{for }0<\eta\le\frac1{2m_\sigma}.
\end{equation*}
Together with $\omega_d\eta^dg(\eta)\le G(\eta)$, the two bounds show that $g(\eta)$ and $G(\eta)/\eta^d$ are of order
$\eta^{2\sigma-d}$ at small scales, as for the Riesz kernel with $s=d-2\sigma\in(d-2,d)$.

On the remaining interval $[\frac1{2m_\sigma},1]$, $g$ is nonincreasing and $G$ is nondecreasing, so
\begin{equation*}
  \frac{\eta^d\,g(\eta)}{G(\eta)}\ge\frac{(2m_\sigma)^{-d}\,g(1)}{G(1)}>0\qquad\text{for }\frac1{2m_\sigma}\le\eta\le1 .
\end{equation*}
So \eqref{eq:A3} holds on $(0,1]$ with $c_\star=\min\big\{c_\sigma,\frac{g(1)}{(2m_\sigma)^dG(1)}\big\}$, which depends
only on $d$ and $\sigma$, and $g$ is a regular K\"all\'en--Lehmann kernel. As $\sigma\to0$ the operator
$\frac1\sigma\big((1-\Delta)^\sigma-1\big)$ tends to $\log(1-\Delta)$, whose Green function fails \eqref{eq:A3} by
Appendix~\ref{app:loglap}.

\subsection[A kernel not comparable to a Riesz kernel]{A kernel not comparable to a Riesz kernel}\label{app:logcorr}
Let $d=3$ and $\varrho_0(\dd m)=(1+\log m)\mathbf 1_{\{m\ge1\}}\,\dd m$. The integrability condition holds, since
$(1+m^2)^{-1}(1+\log m)\le m^{-2}(1+\log m)$ is integrable on $[1,\infty)$. In dimension $3$,
$Y_m(x)=\frac{e^{-m\abs x}}{4\pi\abs x}$. Let $r=\abs x>0$. Then $\int_1^\infty e^{-mr}\,\dd m=\frac{e^{-r}}r$, and an
integration by parts gives
\begin{equation*}
  \int_1^\infty\log m\,e^{-mr}\,\dd m=\frac1r\int_1^\infty\frac{e^{-mr}}m\,\dd m=\frac{E_1(r)}r,\qquad
  E_1(r)=\int_r^\infty\frac{e^{-t}}t\,\dd t .
\end{equation*}
Hence, by Tonelli's theorem,
\begin{equation*}
  g(x)=\frac1{4\pi r}\int_1^\infty(1+\log m)\,e^{-mr}\,\dd m=\frac{e^{-r}+E_1(r)}{4\pi r^2}>0 .
\end{equation*}
As $r\to0$, $E_1(r)=\log\frac1r-\gamma_E+O(r)$ with $\gamma_E$ the Euler constant, so $4\pi r^2g(r)=\log\frac1r+1-\gamma_E+O(r)$. Thus $r^2g(r)\to\infty$
and $r^sg(r)\to0$ for every $s>2$, so $g$ is not bounded above and below by multiples of a Riesz kernel $\abs x^{-s}$
near the origin.

Since $E_1'(r)=-e^{-r}/r$ and $rE_1(r)\to0$ as $r\to0$, an integration by parts gives
$\int_0^\eta E_1=\eta E_1(\eta)+1-e^{-\eta}$, so in polar coordinates
\begin{equation*}
  G(\eta)=4\pi\int_0^\eta r^2g(r)\,\dd r=\int_0^\eta\big(e^{-r}+E_1(r)\big)\,\dd r=2\big(1-e^{-\eta}\big)+\eta E_1(\eta).
\end{equation*}
Let $0<\eta\le1$. Since $1-e^{-\eta}\le\eta$, we have $G(\eta)\le\eta(2+E_1(\eta))$. For $b\ge0$ and $0<a\le2$,
$\frac{a+b}{2+b}\ge\frac a2$, so with $a=e^{-\eta}$ and $b=E_1(\eta)$,
\begin{equation*}
  \frac{\eta^3g(\eta)}{G(\eta)}\ge\frac{e^{-\eta}+E_1(\eta)}{4\pi\big(2+E_1(\eta)\big)}\ge\frac{e^{-\eta}}{8\pi}\ge\frac1{8\pi e}.
\end{equation*}
So \eqref{eq:A3} holds with $c_\star=\frac1{8\pi e}$, and $g$ is a regular K\"all\'en--Lehmann kernel. Numerically,
$\eta^3g(\eta)/G(\eta)$ increases from about $0.031$ at $\eta=1$ to $\frac1{4\pi}$ as $\eta\to0$. Finally,
$E_1(\eta)\le\int_\eta^1\frac{\dd t}t+\int_1^\infty e^{-t}\,\dd t=\log\frac1\eta+e^{-1}$, so
\begin{equation*}
  G(\eta)\le\eta\Big(3+\log\frac1\eta\Big)\qquad(0<\eta\le1).
\end{equation*}
If $2\lambda\le1$, this and $\log\frac1{2\lambda}\le\log\frac1\lambda=\frac13\log(N\norm\mu)$ give
$\norm\mu\,G(2\lambda)\le2\norm\mu\lambda\big(3+\frac13\log(N\norm\mu)\big)$, and $\norm\mu\lambda=\norm\mu^{2/3}N^{-1/3}$
because $\norm\mu\lambda^3=\frac1N$. For $N\norm\mu\ge8$ we have $3\le\frac3{\log8}\log(N\norm\mu)$, which gives the
bound in Remark~\ref{rem:RS}.

\subsection{The kernel of \texorpdfstring{$\log(1-\Delta)$}{log(1-Delta)}}\label{app:loglap}
Let $d\ge3$ and $\widehat g(\xi)=1/\log(1+\abs\xi^2)$, the Green function of $\log(1-\Delta)$. Since
$\widehat g$ decays only logarithmically, $g$ is barely integrable at the origin, and $G(\eta)$ is much larger
than $\eta^dg(\eta)$.

The function $u\mapsto\log(1+u)$ is a complete Bernstein function \cite[Section~16.4]{SSV}, so
$u\mapsto1/\log(1+u)$ is a Stieltjes function by \cite[Theorem~7.3]{SSV}. We compute its measure by the Stieltjes inversion formula (see \cite[Chapter~6]{SSV}).
The function $f(z)=1/\log(1+z)$ is holomorphic on
$\mathbb C\setminus(-\infty,-1]$ except for a simple pole at $z=0$ with residue $1$, since $\log(1+z)=z+O(z^2)$. For $t>1$
the boundary values of $\log(1+z)$ at $z=-t\pm i0$ are $\log(t-1)\pm i\pi$, so
\begin{equation*}
  f(-t+i0)-f(-t-i0)=\frac{-2\pi i}{\log^2(t-1)+\pi^2}.
\end{equation*}
Let $u>0$ and $R>u+1$. Let $\mathcal C_R$ be the boundary of $\{\abs z<R\}\setminus[-R,-1]$, traversed counterclockwise: the
circle $\abs z=R$, the upper edge of the cut from $-R$ to $-1$, and the lower edge back to $-R$. The function
$z\mapsto f(z)/(z-u)$ has poles at $z=u$, with residue $f(u)$, and at $z=0$, with residue $-1/u$, so
\begin{equation*}
  \frac1{2\pi i}\oint_{\mathcal C_R}\frac{f(z)}{z-u}\,\dd z=f(u)-\frac1u .
\end{equation*}
On the edges $z=-t$ with $1<t<R$ and $\dd z=-\dd t$. The upper edge runs from $t=R$ to $t=1$ and the lower edge from $t=1$
to $t=R$, so together they contribute
\begin{equation*}
  \frac1{2\pi i}\int_1^R\frac{f(-t-i0)-f(-t+i0)}{t+u}\,\dd t=\int_1^R\frac{\dd t}{(t+u)\big(\log^2(t-1)+\pi^2\big)}.
\end{equation*}
Near $z=-1$ the function $f$ tends to $0$, so a small circle around $-1$ contributes nothing in the limit. On $\abs z=R$
we have $\abs{\log(1+z)}\ge\log(R-1)$, so the circle contributes at most $\frac{R}{(R-u)\log(R-1)}\to0$. Letting
$R\to\infty$,
\begin{equation*}
  \frac1{\log(1+u)}=\frac1u+\int_1^\infty\frac{\dd t}{(u+t)\big(\log^2(t-1)+\pi^2\big)}\qquad(u>0).
\end{equation*}
With $u=\abs\xi^2$ and $t=m^2$ this is \eqref{eq:super} with
\begin{equation*}
  \varrho_0(\dd m)=\delta_0+\frac{2m}{\log^2(m^2-1)+\pi^2}\,\mathbf 1_{\{m>1\}}\,\dd m .
\end{equation*}
The density is at most $\frac{2m}{\pi^2}$. For $m\ge2$ we have $m^2-1\ge\frac34m^2$, so $\log(m^2-1)\ge2\log m-\log\frac43\ge\log m$
and
\begin{equation*}
  \frac{2m}{\log^2(m^2-1)+\pi^2}\le\frac{2m}{\log^2m},\qquad\text{so}\qquad
  \frac1{1+m^2}\cdot\frac{2m}{\log^2(m^2-1)+\pi^2}\le\frac2{m\log^2m}\qquad(m\ge2).
\end{equation*}
The right side is integrable on $[2,\infty)$, so the integrability condition holds. By the discussion before
Definition~\ref{def:adm}, $g>0$ is locally integrable.

We first bound $G$ from below. If $m\eta\ge1$, then $\mathcal V_m(\eta)\ge\int_{B_{1/m}}Y_m\ge c_1\int_{B_{1/m}}\abs x^{2-d}\,\dd x
  =\frac{c_1d\,\omega_d}2\,m^{-2}$ by \eqref{eq:Ylower}. Let $\eta\le\frac14$, so that every $m\ge1/\eta$ satisfies
$m\ge4$. For such $m$, $0<\log(m^2-1)\le2\log m$ and $\pi^2\le\frac{\pi^2}{\log^24}\log^2m\le6\log^2m$, so
\begin{equation*}
  \frac{2m}{\log^2(m^2-1)+\pi^2}\ge\frac{2m}{4\log^2m+6\log^2m}=\frac m{5\log^2m}.
\end{equation*}
By Tonelli,
\begin{equation*}
  G(\eta)=\int\mathcal V_m(\eta)\,\varrho_0(\dd m)\ge\frac{c_1d\,\omega_d}2\int_{1/\eta}^\infty\frac1{m^2}\cdot\frac{m\,\dd m}{5\log^2m}
  =\frac{c_1d\,\omega_d}{10}\cdot\frac1{\log(1/\eta)} .
\end{equation*}

To bound $g$ from above, let $\eta\le\frac14$ and $A:=2^{(d-2)/2}c_d$, so that
$Y_m(\eta)\le A\,\eta^{2-d}e^{-m\eta/\sqrt2}$ by \eqref{eq:tail}. Split the masses $m>1$ at $\eta^{-1/2}\ge2$. On
$1<m\le\eta^{-1/2}$ we use $e^{-m\eta/\sqrt2}\le1$ and the density bound $\frac{2m}{\pi^2}$. On $m>\eta^{-1/2}$ we use
$\log m\ge\frac12\log\frac1\eta$, so the density is at most $\frac{8m}{\log^2(1/\eta)}$, and
$\int_0^\infty m\,e^{-m\eta/\sqrt2}\,\dd m=\frac2{\eta^2}$. With $Y_0(\eta)=c_d\eta^{2-d}$ for the atom at $m=0$, and extending the first integral down to
$m=0$,
\begin{equation*}
  g(\eta)\le c_d\,\eta^{2-d}+A\,\eta^{2-d}\int_0^{\eta^{-1/2}}\frac{2m}{\pi^2}\,\dd m+\frac{8A\,\eta^{2-d}}{\log^2(1/\eta)}\cdot\frac2{\eta^2}
  =\eta^{-d}\Big(c_d\,\eta^2+\frac{A}{\pi^2}\,\eta+\frac{16A}{\log^2(1/\eta)}\Big).
\end{equation*}
The derivative of $\eta\log^2\eta$ is $\log\eta\,(\log\eta+2)$. It vanishes in $(0,1)$ only at
$\eta=e^{-2}$, so $\eta\log^2(1/\eta)$ has maximum $4e^{-2}<1$ on $(0,1]$. Hence $\eta^2\le\eta\le\log^{-2}(1/\eta)$, and
\begin{equation*}
  \eta^d\,g(\eta)\le\frac{c_d+A/\pi^2+16A}{\log^2(1/\eta)}\qquad\text{for }0<\eta\le\tfrac14 .
\end{equation*}

Dividing the two bounds,
\begin{equation*}
  \frac{\eta^d\,g(\eta)}{G(\eta)}\le\frac{10\,(c_d+A/\pi^2+16A)}{c_1d\,\omega_d}\cdot\frac1{\log(1/\eta)}\longrightarrow0
  \qquad(\eta\to0),
\end{equation*}
so no $c_\star>0$ satisfies \eqref{eq:A3}, and $g$ is not a regular K\"all\'en--Lehmann kernel.

\subsection{Sub-Coulomb and logarithmic kernels}\label{app:outside}
For $0<s<d-2$, part of the range of \cite{HRS25}, $g$ is not a regular K\"all\'en--Lehmann kernel. For
any positive measure $\varrho_0$ the function
$\abs\xi^2\int\frac{\varrho_0(\dd m)}{\abs\xi^2+m^2}=\int\frac{\abs\xi^2}{\abs\xi^2+m^2}\,\varrho_0(\dd m)$ is nondecreasing in
$\abs\xi$, since each integrand is. This is the fact that $u\mapsto u\,h(u)$ is a complete Bernstein function, hence
nondecreasing, whenever $h$ is a Stieltjes function \cite[Theorem~6.2]{SSV}. On the other hand $\abs\xi^2\,\widehat g(\xi)$ is a positive multiple of $\abs\xi^{s-d+2}$, which is strictly decreasing when $s<d-2$. Therefore $\widehat g$ is not of the form \eqref{eq:super}.

In \eqref{eq:riesz} the logarithmic case $s=0$ is allowed only when $0\in[d-2,d)$, that is $d\in\{1,2\}$.
For $d=2$ the kernel $-\log\abs x$ is $2\pi$ times the Coulomb kernel, the fundamental solution of $-\Delta$, and for $d=1$
it is the kernel of the log gas. These kernels are outside our class, for two reasons.
\begin{enumerate}
  \item \emph{Sign.} Each $Y_m$ is positive, so every K\"all\'en--Lehmann kernel is positive. But $-\log\abs x<0$ for
        $\abs x>1$, and $-\log\abs x+a<0$ for $\abs x>e^a$, so no additive constant repairs this.
  \item \emph{No massless Yukawa kernel.} The analogue of $Y_0$ does not exist in $d\le2$. By \eqref{eq:heatrep} it would be
        \begin{equation*}
          \int_0^\infty p_t(x)\,\dd t=\int_0^\infty(4\pi t)^{-d/2}e^{-\abs x^2/(4t)}\,\dd t=\infty,
        \end{equation*}
        because $e^{-\abs x^2/(4t)}\ge e^{-1}$ for $t\ge\abs x^2/4$ and $\int_{\abs x^2/4}^\infty t^{-d/2}\,\dd t=\infty$ when $d\le2$. Consequently the
        Coulomb kernel in $d=2$ is not a limit of the $Y_m$ as $m\to0$ either. For $d=2$, $Y_m(x)=\frac1{2\pi}K_0(m\abs x)$, and
        $K_0(z)=\log\frac2z-\gamma_E+o(1)$ as $z\to0$, with $\gamma_E$ the Euler constant. Hence
        \begin{equation*}
          Y_m(x)-\frac1{2\pi}\log\frac1m\ \longrightarrow\ \frac1{2\pi}\Big(-\log\abs x+\log2-\gamma_E\Big)\qquad(m\to0),
        \end{equation*}
        so the logarithmic kernel appears only after subtracting the divergent constant $\frac1{2\pi}\log\frac1m$, and the limit
        is negative for $\abs x>2e^{-\gamma_E}$.
\end{enumerate}
Our proofs also use $d\ge3$ directly, through the bounds of Section~\ref{sec:prelim}. For $d=2$ the bound
\eqref{eq:kernelbd} with $\alpha=0$ is not uniform as $m\to0$, since $Y_m(x)$ grows like $\frac1{2\pi}\log\frac1m$. Kernels
whose measure $\varrho_0$ is supported away from $0$ might be treated with constants depending on the bottom of the
support, but we do not pursue this. Since $s=0$ does not occur when $d\ge3$,
the term $-\frac{\log\lambda}{2N}\mathbf 1_{\{s=0\}}$ of \eqref{eq:RS} has no counterpart in \eqref{eq:main}.

\end{document}